\documentclass[12pt,reqno,a4paper]{amsart}
\usepackage{hyperref}
\usepackage{enumerate}
\usepackage[left=0.72in, right=0.72in, top= 0.85in, bottom=1.6in]{geometry}
\usepackage{amsmath,amssymb,amsthm,amsfonts}
\usepackage{nicematrix}  
\usepackage{xcolor}      
\usepackage{float}       
\usepackage{caption}     

\usepackage{graphicx}
\usepackage{tikz}
\usetikzlibrary{graphs, graphs.standard}

\tikzset{
	modal/.style={>=stealth’,shorten >=1pt,shorten <=1pt,auto,node distance=1.5cm,
		semithick},
	world/.style={circle, draw,minimum size=.1cm,fill=gray!15},
	point/.style={circle,draw,inner sep=0.3mm,fill=black},
	circ/.style={circle,draw,inner sep=0.1mm,fill=white},
	reflexive above/.style={->,loop,looseness=7,in=120,out=60},
	reflexive below/.style={->,loop,looseness=7,in=240,out=300},
	reflexive left/.style={->,loop,looseness=7,in=150,out=210},
	reflexive right/.style={->,loop,looseness=7,in=30,out=330}
}

\usetikzlibrary{shapes}
\usetikzlibrary{plotmarks}
\usetikzlibrary{arrows}
\usetikzlibrary{positioning}
\theoremstyle{definition}
\newtheorem{defn}{Definition}[section]

\newtheorem{prop}[defn]{Proposition}
\newtheorem{thm}[defn]{Theorem}

\newtheorem{conjecture}[defn]{Conjecture}

\newtheorem{lem}[defn]{Lemma}

\newtheorem{remark}[defn]{Remark}

\newtheorem{claim}[defn]{Claim}
\title[AVD total coloring]{Adjacent vertex distinguishing total coloring of certain classes of lexicographic and Indu--Bala products}

\author{Amitayu Banerjee}
\address{Department of Logic, E\"otv\"os Lor\'and University, Budapest, Hungary.}
\email[Corresponding author]{banerjee.amitayu@gmail.com}

\author{Jayabalan Geetha}
\author{Kanagasabapathi Somasundaram}
\address{Department of Mathematics, Amrita School of Physical Sciences- Coimbatore,
Amrita Vishwa Vidyapeetham, India.}
\email{j\_geetha@cb.amrita.edu, s\_sundaram@cb.amrita.edu}

\date{}

\makeatletter
\@namedef{subjclassname@2020}{\textup{2020} Mathematics Subject Classification}
\makeatother
\begin{document}
\begin{abstract}
The {\em adjacent vertex distinguishing} (AVD)-{\em total chromatic number} of a graph $G$, denoted by $\chi''_{a}(G)$, is the least integer $k$ for which $G$ has a proper total coloring $f$ with $k$ colors such that $C_G(u)\neq C_G(v)$ for every edge $uv\in E(G)$, where $C_G(u)=\{f(u)\}\cup\{f(uw):uw\in E(G)\}$ is the color set of the vertex $u$.
The {\em AVD-total coloring conjecture} asserts that $\chi''_a(G) \le \Delta(G) + 3$ for every simple graph $G$.
In this paper, we prove the following results, 
where $G\circ H$ and $D_{\mathrm{lex}}(G,H)$ denote the lexicographic and deleted lexicographic products of two graphs $G$ and $H$, respectively:

\begin{enumerate}
    \item If $G$ is a bipartite graph and $H\in\{P_n,K_{r,s}\}$,
where $n\geq 4$ and $r,s\geq 2$, then
$\chi''_a(G\circ H)\leq\Delta(G\circ H)+3$.
Moreover, for every even integer $m\geq 4$,
$\chi''_a(G\circ C_m)\leq\Delta(G\circ C_m)+2$,
and for every $n\geq 4$,
$\chi''_a(D_{\mathrm{lex}}(G,P_n))
\leq\Delta(D_{\mathrm{lex}}(G,P_n))+2$.
If $G$ has two adjacent vertices of maximum degree, then
$\chi''_a(G\circ H)\geq\Delta(G\circ H)+2$
for $H\in\{P_n,C_n,K_{r,s}\}$.

    \item If $\chi''_{a}(G)=\Delta(G)+2$ and $G$ has no universal vertex, then 
    $\chi''_{a}(P_n\circ G)=\Delta(P_n\circ G)+2$ for any $n\geq 4$.

    \item If $\chi''_{a}(G)=\Delta(G)+k$ for some
$k\in\{1,2,3\}$, then
$\chi''_{a}(K_{r,s}\circ G)\leq \Delta(K_{r,s}\circ G)+k$
whenever $r\ne s$. Moreover, if $k=1$ and $r=s$, then
$\chi''_{a}(K_{r,s}\circ G)\leq\Delta(K_{r,s}\circ G)+3$.

    \item If $n\geq 3$ is even and 
    $G$ is a graph of order 
    at least $3$ that satisfies
    $\chi''_{a}(G)\leq \Delta(G)+3$, then $\Delta(C_n\circ G)+2 \leq \chi''_{a}(C_n\circ G) \leq \Delta(C_n\circ G)+3$. 
\end{enumerate}
Finally, we use Latin squares to prove that if $G_1$ and $G_2$ are graphs of orders $m$ and $n$, respectively, such that $n>m+1$, $\Delta(G_1)>\Delta(G_2)$, and $G_1$ satisfies the total coloring conjecture, then the Indu Bala product $G_1\blacktriangledown G_2$ satisfies the AVD-total coloring conjecture.

\end{abstract}

\maketitle
\section{Introduction}
All graphs considered in this paper are finite, undirected, nontrivial, and simple.
For a graph $G$, let $V(G)$ and $E(G)$ denote its vertex set and edge set, respectively, and let $\Delta(G)$ denote its maximum degree.
For $v \in V (G)$, let $\deg_{G}(v)$ denote the degree of $v$.
A \emph{proper edge coloring} of $G$ is an assignment of colors to the edges such that no two adjacent edges receive the same color.
The {\em chromatic index} of a graph $G$, denoted by $\chi'(G)$, is the least integer $k$ such that $G$ admits a proper edge coloring with $k$ colors.
By Vizing’s theorem, $\chi'(G)$ is either $\Delta(G)$ or $\Delta(G)+1$.
If $\chi'(G)=\Delta(G)$, then $G$ is called a class-I graph, and if $\chi'(G)=\Delta(G)+1$, then $G$ is called a class-II graph. 
A \emph{proper total coloring} of $G$ is an assignment of colors to the vertices and the edges such that $(i)$ no two adjacent vertices receive the same color, $(ii)$ no two adjacent edges receive the same color, and $(iii)$ if an edge $e$ is incident with a vertex $v$, then $v$ and $e$ receive different colors.
The minimum number of colors required for a proper total coloring of $G$ is called the \emph{total chromatic number} of $G$, denoted by $\chi''(G)$.
The following conjecture was independently posed by Behzad \cite{Beh1965} and Vizing \cite{Viz1968}. 

\begin{conjecture}[Total Coloring Conjecture (TCC)]\label{Conjecture 1.1}
For any graph $G$, $\chi''(G) \leq \Delta(G) + 2$.
\end{conjecture}

Detailed surveys of results on the total chromatic number can be found
in Yap \cite{Yap1996}, Borodin \cite{Bor1989}, and Geetha et al. \cite{GNS2023}.
The {\em adjacent vertex distinguishing} (AVD)-{\em total chromatic number}
of $G$, denoted by $\chi''_{a}(G)$, is the least integer $k$ such that $G$ admits a proper total coloring $f$ with $k$ colors satisfying $C_G(u)\neq C_G(v)$ for every edge $uv\in E(G)$, where
$C_G(u)=\{f(u)\}\cup\{f(uw):uw\in E(G)\}$ is the color set of the vertex $u$.
Zhang et al. \cite{ZCYLW2005} posed the following conjecture.

\begin{conjecture}\label{Conjecture 1.2}(AVD-TCC). For any graph $G$, $\chi''_{a}(G) \leq \Delta(G) +3$.
\end{conjecture}

We say that a graph $G$ is of {\em Type $i$} if $\chi''(G) = \Delta(G) + i$ for $i\in\{1,2\}$ and of {\em AVD-Type $j$} if $\chi''_{a}(G) = \Delta(G) + j$ for $j\in\{1,2,3\}$. 

\subsection{Product Graphs} The lexicographic product of the graphs $H$ and $G$ was introduced by Harary in \cite{Har1959} and Sabidussi in \cite{Sab1959}, while the deleted lexicographic product was introduced by Miklavi\v{c} and Milani\v{c} \cite{MM2011} and further studied by Frelih and Miklavi\v{c} \cite{FM2013}.

\begin{defn}
The {\em lexicographic product} of $G$ and $H$, denoted by $G \circ H$, is a graph with the vertex set 
$V(G)\times V(H)$ and the edge set  
\begin{align*}
\Bigl\{
((g,h),(g',h'))
:
\bigl(g=g' \text{, } hh'\in E(H)\bigr)
\text{ or }
gg'\in E(G)
\Bigr\}.
\end{align*}

The {\em deleted lexicographic product} of $G$ and $H$, 
denoted by $D_{\mathrm{lex}}(G, H)$, is a graph with the vertex set 
$V(G) \times V(H)$ and the edge set 
\[
\Bigl\{ ((g_1, h_1), (g_2, h_2)) : (g_1 g_2 \in E(G), h_1 \neq h_2) 
\text{ or } (h_1 h_2 \in E(H), g_1 = g_2) \Bigr\}.
\]
The lexicographic and deleted lexicographic products are not commutative.
\end{defn}

The \emph{Indu--Bala product} of two graphs was introduced by Indulal and Balakrishnan \cite{IB2016}.

\begin{figure}[htbp]
\centering
\begin{tikzpicture}[
    scale=0.7,
    every node/.style={transform shape},
    vertexG/.style={circle, draw=black, fill=white, thick, minimum size=20pt, inner sep=1pt, font=\scriptsize},
    vertexH/.style={circle, draw=black, fill=black!15, thick, minimum size=20pt, inner sep=1pt, font=\scriptsize},
    edgeG/.style={black, very thick},
    edgeH/.style={black, very thick},
    edgeJoin/.style={black!75, thin, densely dotted},
    edgeBridge/.style={black, thick, dashed}
]


\node[vertexG] (u1_1) at (-5.4,  0.8) {$u_{1,1}$};
\node[vertexG] (u2_1) at (-3.6,  0.8) {$u_{2,1}$};
\node[vertexG] (u3_1) at (-3.6, -0.8) {$u_{3,1}$};
\node[vertexG] (u4_1) at (-5.4, -0.8) {$u_{4,1}$};

\node[vertexH] (v1_1) at (-1.5,  1.8) {$v_{1,1}$};
\node[vertexH] (v2_1) at (-1.5,  0.0) {$v_{2,1}$};
\node[vertexH] (v3_1) at (-1.5, -1.8) {$v_{3,1}$};

\node[vertexH] (v1_2) at ( 1.5,  1.8) {$v_{1,2}$};
\node[vertexH] (v2_2) at ( 1.5,  0.0) {$v_{2,2}$};
\node[vertexH] (v3_2) at ( 1.5, -1.8) {$v_{3,2}$};

\node[vertexG] (u1_2) at ( 3.6,  0.8) {$u_{1,2}$};
\node[vertexG] (u2_2) at ( 5.4,  0.8) {$u_{2,2}$};
\node[vertexG] (u3_2) at ( 5.4, -0.8) {$u_{3,2}$};
\node[vertexG] (u4_2) at ( 3.6, -0.8) {$u_{4,2}$};


\foreach \c in {1,2} {
    \foreach \i in {1,...,4} {
        \foreach \j in {1,...,3} {
            \draw[edgeJoin] (u\i_\c) -- (v\j_\c);
        }
    }
}

\foreach \c in {1,2} {
    \draw[edgeG] (u1_\c) -- (u2_\c) -- (u3_\c) -- (u4_\c) -- (u1_\c);
}

\foreach \c in {1,2} {
    \draw[edgeH] (v1_\c) -- (v2_\c) -- (v3_\c);
}

\foreach \j in {1,...,3} {
    \draw[edgeBridge] (v\j_1) -- (v\j_2);
}

\node[font=\small] at (-3.5, -2.4) {Copy 1 ($C_4 \vee P_3$)};
\node[font=\small] at ( 3.5, -2.4) {Copy 2 ($C_4 \vee P_3$)};

\end{tikzpicture}
\caption{The Indu--Bala product $C_4 \blacktriangledown P_3$.}
\label{Figure 1}
\end{figure}
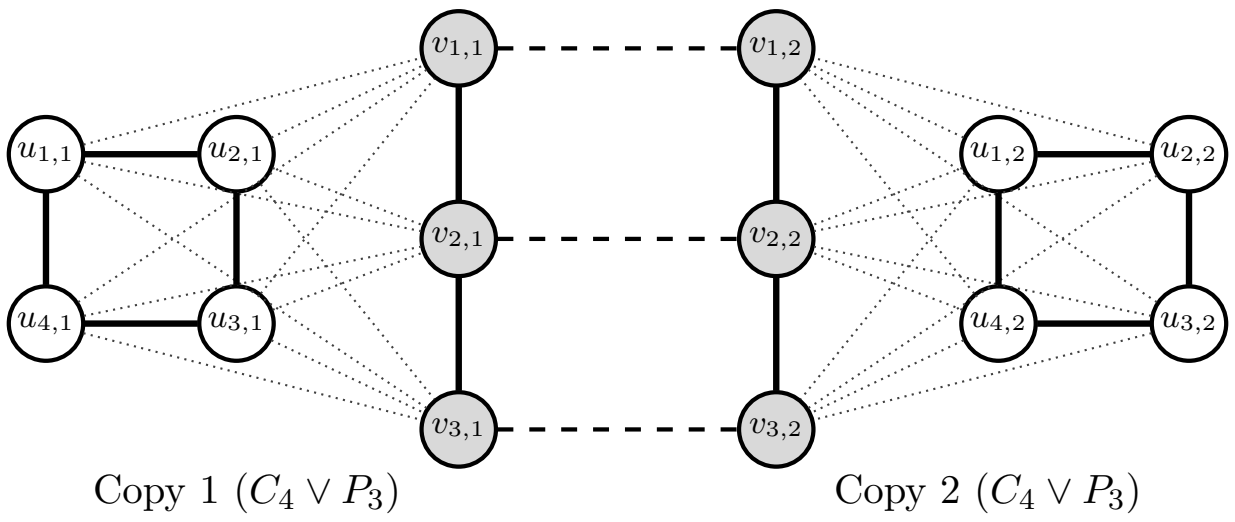

\begin{defn}
The {\em join} of two graphs $G$ and $H$, denoted by $G\vee H$, is obtained by taking $G$ and $H$ and adding
edges between every vertex of $G$ and every vertex of $H$.
The \emph{Indu--Bala product} of $G$ and $H$~\cite{IB2016, SGV2023, SS2026}, denoted by $G\blacktriangledown H$, is obtained from two disjoint copies of the join $G\vee H$ by joining the corresponding vertices belonging to the two copies of $H$.
The maximum degree of $G\blacktriangledown H$ is $\Delta(G\blacktriangledown H)=\max\{\Delta(G)+m,\ \Delta(H)+n+1\}$ where $n$ and $m$ represent the orders of $G$ and $H$ respectively. 
The Indu--Bala product is not commutative. 
Figure \ref{Figure 1} represents the Indu--Bala product of a cycle graph $C_4$ and a path $P_3$.
\end{defn}

\subsection{Previous Results}
Geetha et al. \cite{GK2018}, Sandhiya et al. \cite{SGS2024, SGS2022}, and Vignesh et al. \cite{VGS2018} studied the total chromatic number of lexicographic and deleted lexicographic products, whereas the total chromatic number of Indu–Bala products was studied in \cite{SGV2023, SS2026}.
Baril et al. \cite{BKT2012} and Wang \cite{Wang2017} investigated the AVD-total chromatic number of the Cartesian product, the  direct product, the lexicographic product, and the strong product for several classes of graphs. 
Tian and Wang \cite{TW2015} studied the AVD-total chromatic number for the lexicographic products of two graphs $G$ and $H$ and obtained the exact values of $\chi''_{a}(G\circ H)$ 
in each of the following cases:

\begin{enumerate}
    \item $G$ is a cycle of order $n \ge 3$ and $H$ is an empty graph of order $m \ge 2$, where $nm$ is even;
    \item $G$ is a tree of order $n \ge 3$ and $H$ is an empty graph of order $m \ge 2$;
    \item $G$ is a complete graph of order $n \ge 2$ and $H$ is an empty graph of order $m \ge 2$, where $nm$ is even;
    \item $G$ is a complete graph of order $n \ge 2$ and $H$ is a bipartite graph of order $m \ge 4$ with bipartition $(X, Y)$, where $|X|$ and $|Y|$ are even.
\end{enumerate}

In \cite{BGS2026}, the authors studied the AVD-total chromatic number for some new classes of Cartesian products, lexicographic products, skew products, comb products, and Indu--Bala products.

\subsection{Main Results}

\begin{enumerate}
    \item (Theorem \ref{Theorem 3.1}) If $G$ is AVD-Type 2 and has no universal vertex, then $\chi''_{a}(P_n\circ G)= \Delta(P_n\circ G)+2$ for every integer $n\geq 4$.
\vspace{2mm}

    \item (Theorems \ref{Theorem 3.3} and \ref{Theorem 3.4}) If $G$ is bipartite, then
$\chi''_a(D_{\mathrm{lex}}(G,P_n))
\leq \Delta(D_{\mathrm{lex}}(G,P_n))+2$ for $n\geq 3$,
and
$\chi''_a(G\circ P_n)
\leq \Delta(G\circ P_n)+3$ for $n\geq 4$.

Moreover, if $G$ has two adjacent vertices of maximum degree, then $\chi''_{a}(D_{\mathrm{lex}}(G,P_n))= \Delta(D_{\mathrm{lex}}(G,P_n))+2$ and $\chi''_a(G\circ P_n)
\in\{\Delta(G\circ P_n)+2,\Delta(G\circ P_n)+3\}$ for any integer $n\geq 4$.
\vspace{2mm}

    \item (Theorem \ref{Theorem 4.1}) If $n\geq 3$ is an even integer and $G$ is a graph of order at least $3$ that satisfies Conjecture \ref{Conjecture 1.2}, 
    then $\chi''_{a}(C_n\circ G)\in \{\Delta(C_n\circ G)+2,\Delta(C_n\circ G)+3\}$.
\vspace{2mm}

    \item (Theorem \ref{Theorem 4.3}) If $G$ is a bipartite graph that has two adjacent vertices of maximum
    degree, then $\chi''_a(G \circ C_n)= \Delta(G \circ C_n) + 2$ for every even integer $n\geq 4$.
\vspace{2mm}
   
    \item (Theorem \ref{Theorem 5.1}) 
    If $G$ is a bipartite graph and $r,s\geq 2$, then
$\chi''_a(G\circ K_{r,s})
\leq \Delta(G\circ K_{r,s})+3$. 
Moreover, if $G$ has two adjacent vertices of maximum degree, then $\chi''_a(G\circ K_{r,s})\in \{\Delta(G\circ K_{r,s})+2,
\Delta(G\circ K_{r,s})+3\}$. 
\vspace{2mm}

    \item (Theorem \ref{Theorem 5.2}, Remark \ref{Remark 5.3}) If 
    $G$ is AVD-Type 1, then $\chi''_{a}(K_{r,s}\circ G)=\Delta(K_{r,s}\circ G)+1$ if $r\neq s$ and $K_{r,s}\circ G$ satisfies Conjecture \ref{Conjecture 1.2} if $r=s$.
    Moreover, if $G$ is AVD-Type $k$
    for some
$k\in\{2,3\}$, then
$\chi''_{a}(K_{r,s}\circ G)\leq \Delta(K_{r,s}\circ G)+k$
whenever $r\ne s$. 

\vspace{2mm}

    \item (Theorem \ref{Theorem 6.1})
    Let $G_1$ and $G_2$ be graphs of order $m$ and $n$, respectively, such that
    \begin{enumerate}
        \item $n>m+1$,
        \item $\Delta(G_1)>\Delta(G_2)$,
        \item $G_1$ satisfies Conjecture \ref{Conjecture 1.1}.  
    \end{enumerate}
    Then $G=G_1\blacktriangledown G_2$ satisfies Conjecture \ref{Conjecture 1.2}.


\end{enumerate}

We use Latin squares to prove Theorem \ref{Theorem 6.1}.

\section{Preliminaries}


It is easy to see that if $G$ has two adjacent vertices of maximum degree, then $\chi''_{a}(G) \geq \Delta(G)+2$.
This observation was noted in the proof of 
\cite[Lemma 1.5]{TW2015} as well as in \cite{ZCYLW2005}.

\begin{prop}\label{Proposition 2.1}
{\em Let $G$ and $H$ be two graphs. 
If $G$ has two adjacent vertices of maximum degree, then $G\circ H$ also has two adjacent vertices of maximum degree. Thus, $\chi''_{a}(G\circ H) \geq \Delta(G\circ H)+2$.
}
\end{prop}

\begin{proof}
Let $v_{\max} \in V(H)$ be an arbitrary vertex of maximum degree in $H$ and $u_1,u_2\in V(G)$ be two adjacent vertices of maximum degree in $G$. 
Let $x = (u_1, v_{\max})$ and $y = (u_2, v_{\max})$ be two vertices of $G\circ H$. 
Since $u_1u_2 \in E(G)$, we have $xy \in E(G\circ H)$. Moreover,
\[
\text{deg}_{G\circ H}(x) = \text{deg}_{G\circ H}(y) = \Delta(G)|V(H)| + \Delta(H) = \Delta(G\circ H).
\]
Thus, $x$ and $y$ are adjacent vertices of the maximum degree in $G\circ H$.
\end{proof}

\begin{prop}\label{Proposition 2.2}
{\em Let $G$ and $H$ be two graphs. If $G$ has two adjacent vertices of maximum degree and $H$ has at least two distinct vertices of maximum degree, then $D_{\mathrm{lex}}(G, H)$ also has two adjacent vertices of maximum degree. Consequently, $\chi''_{a}(D_{\mathrm{lex}}(G, H)) \geq \Delta(D_{\mathrm{lex}}(G, H))+2$.}
\end{prop}

\begin{proof}
Let $u_1, u_2 \in V(G)$ be two adjacent vertices of maximum degree in $G$, and let $v_1, v_2 \in V(H)$ be two distinct vertices of maximum degree in $H$. 
Let $x = (u_1, v_1)$ and $y = (u_2, v_2)$ be two vertices of $D_{\mathrm{lex}}(G, H)$. Since $u_1u_2 \in E(G)$ and $v_1 \neq v_2$, it follows from the definition of the deleted lexicographic product that $xy \in E(D_{\mathrm{lex}}(G, H))$. Moreover,
\[
\text{deg}_{D_{\mathrm{lex}}(G, H)}(x) = \text{deg}_{D_{\mathrm{lex}}(G, H)}(y) = (|V(H)| - 1)\Delta(G) + \Delta(H) = \Delta(D_{\mathrm{lex}}(G, H)).
\]
Thus, $x$ and $y$ are adjacent vertices of maximum degree in $D_{\mathrm{lex}}(G, H)$.
\end{proof}

A {\em Latin square} of order $k$ is a $k \times k$ array based on the elements $1, 2,...,k$ such that each element occurs exactly once in each row and exactly once in each column. A Latin square $M = [m_{i,j}]$ of order $k$ is said to be {\em commutative} if $m_{i,j} = m_{j,i}$, for $1 \leq i, j \leq k$. If the rows of $M$ are just cyclic permutations (one shift of the elements to the left) of the previous row, then $M$ is said to be {\em anti-circulant}.

\begin{lem}\cite[Lemmas 2.1, 2.2]{BGS2026}\label{Lemma 2.3}
    {\em Fix $n>2$. Let $M = [m_{i,j}]$ be a Latin square where $m_{i,j} \equiv (i + j)-1 \pmod{n}, 1 \leq m_{i,j} \leq n$, for $1 \leq i, j \leq n$. 
    Then $M$ is an anti-circulant commutative Latin square of order $n$.
    Moreover, if $k,l<n$, and $M'$ is the submatrix of $M$ consisting of the first $k$ rows and the first $l$ columns of $M$, then 
    \begin{enumerate}
        \item no two rows of $M'$ contain the same set of entries,
        \item no two columns of $M'$ contain the same set of entries.
    \end{enumerate}
    }
\end{lem}

\begin{lem}\cite[Theorem 4.3]{BGS2026}\label{Lemma 2.4}{\em Let $G$ be a balanced bipartite graph with a perfect matching and $H$ be a Type 1 nontrivial graph. Then $G\circ H$ satisfies Conjecture \ref{Conjecture 1.2}.}\end{lem}

\begin{lem}[K\H{o}nig's Theorem]\label{Lemma 2.5}
{\em If $G$ is a bipartite graph, then $\chi'(G) = \Delta(G)$.}
\end{lem}

\begin{lem}[\cite{Yap1996}]\label{Lemma 2.6}
{\em For any integer $n \geq 3$ there exists a proper $n$ edge coloring of the complete bipartite graph $K_{n,n}$ such that
$K_{n,n}$ has a perfect matching with $n$ distinct colors.}
\end{lem} 

\section{Lexicographic product of a graph and a path}

\subsection{Lexicographic product of $P_n$ and $G$}
It is easy to see that $\Delta(P_2\circ G)+2 \leq \chi''_{a}(P_2\circ G)$ since $P_2\circ G$ is the join of two copies of $G$. 
We can also see that if $G$ contains adjacent vertices of maximum degree, then $\Delta(P_3 \circ G) + 2\leq \chi''_{a}(P_3 \circ G)$.
The path $P_3$ with the set of vertices $\{u_1,u_2,u_3\}$ has a unique vertex of maximum degree, say $u_2$.
In $P_3\circ G$, let $G_{u_i}$ be the copy of $G$ with respect to the vertex $u_i\in V(P_{3})$.
Then all maximum-degree vertices in $P_3\circ G$ must lie in $G_{u_2}$.
By definition, two vertices $(u_2, v_1)$ and $(u_2, v_2)$ in $G_{u_2}$ are adjacent if and only if $v_1v_2 \in E(G)$. 
Since $G$ contains a pair of adjacent maximum-degree vertices, say $v_1, v_2$, the corresponding vertices $(u_2, v_1)$ and $(u_2, v_2)$ are adjacent vertices of maximum degree in $P_3 \circ G$. 
Thus, $\Delta(P_3\circ G)+2 \leq \chi''_{a}(P_3\circ G)$.\\

\begin{thm}\label{Theorem 3.1}
{\em The following holds:
\begin{enumerate}[$(i)$]
    \item $\Delta(P_n\circ G)+2 \leq \chi''_{a}(P_n\circ G)$, $n\geq 4$.
    
   \item If $G$ is AVD-Type 2  and does not contain any universal vertex, then \\
   $$\chi''_{a}(P_n\circ G)
   \begin{cases}
       \leq \Delta(P_n\circ G)+2,   n=3\\
       = \Delta(P_n\circ G)+2,    n\geq 4.
   \end{cases}$$
   For $n=3$, the equality holds if $G$ contains adjacent vertices of maximum degree. 
\end{enumerate}
}
\end{thm}

\begin{proof}
$(i)$. We note that $P_{n}$ has two adjacent vertices of maximum degree.
By Proposition \ref{Proposition 2.1}, there exists two adjacent vertices of maximum degree in $P_n\circ G$, and so the conclusion follows.

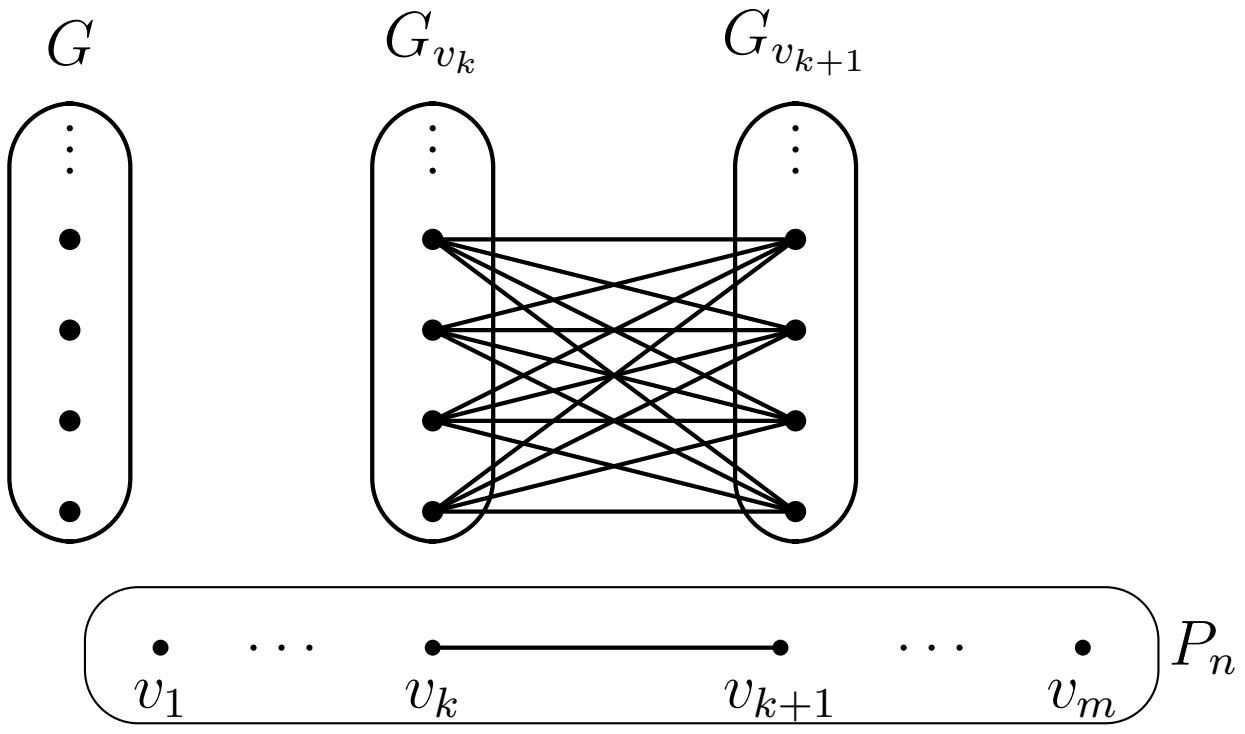
\begin{figure}[ht]
    \centering
    \begin{tikzpicture}[scale=1]

        \draw[thick, rounded corners=12pt] (-3.6,-1.5) rectangle (-2.8,1.4);
        \node at (-3.2,1.2) {$\vdots$};
        \node at (-3.2,1.8) {$G$};

        \fill (-3.2,0.5)  circle (2pt) coordinate (P1);
        \fill (-3.2,-0.1) circle (2pt) coordinate (P2);
        \fill (-3.2,-0.7) circle (2pt) coordinate (P3);
        \fill (-3.2,-1.3) circle (2pt) coordinate (P4);


        \draw[thick, rounded corners=12pt] (-1.2,-1.5) rectangle (-0.4,1.4);
        \node at (-0.8,1.2) {$\vdots$};
        \node at (-0.8,1.8) {$G_{v_k}$};

        \fill (-0.8,0.5)  circle (2pt) coordinate (L1);
        \fill (-0.8,-0.1) circle (2pt) coordinate (L2);
        \fill (-0.8,-0.7) circle (2pt) coordinate (L3);
        \fill (-0.8,-1.3) circle (2pt) coordinate (L4);


        \draw[thick, rounded corners=12pt] (1.2,-1.5) rectangle (2,1.4);
        \node at (1.6,1.2) {$\vdots$};
        \node at (1.6,1.8) {$G_{v_{k+1}}$};

        \fill (1.6,0.5)  circle (2pt) coordinate (R1);
        \fill (1.6,-0.1) circle (2pt) coordinate (R2);
        \fill (1.6,-0.7) circle (2pt) coordinate (R3);
        \fill (1.6,-1.3) circle (2pt) coordinate (R4);




        \draw[thick] (L1) -- (R1);
        \draw[thick] (L1) -- (R2);
        \draw[thick] (L1) -- (R3);
        \draw[thick] (L1) -- (R4);

        \draw[thick] (L2) -- (R1);
        \draw[thick] (L2) -- (R2);
        \draw[thick] (L2) -- (R3);
        \draw[thick] (L2) -- (R4);

        \draw[thick] (L3) -- (R1);
        \draw[thick] (L3) -- (R2);
        \draw[thick] (L3) -- (R3);
        \draw[thick] (L3) -- (R4);

        \draw[thick] (L4) -- (R1);
        \draw[thick] (L4) -- (R2);
        \draw[thick] (L4) -- (R3);
        \draw[thick] (L4) -- (R4);


        \begin{scope}[xshift=0.7cm, yshift=-2.2cm]


            \draw[rounded corners=10pt] (-3.8,-0.5) rectangle (3.3,0.4);
            \node at (3.6,0) {$P_n$};

            \fill (-3.3,0) circle (1.5pt);
            \node[below=2pt] at (-3.3,0) {$v_1$};

            \node at (-2.5,0) {$\ldots$};

            \fill (-1.5,0) circle (1.5pt) coordinate (vk);
            \node[below=2pt] at (-1.5,0) {$v_k$};

            \fill (0.8,0) circle (1.5pt) coordinate (vl);
            \node[below=2pt] at (0.8,0) {$v_{k+1}$};

            \node at (1.8,0) {$\ldots$};

            \fill (2.8,0) circle (1.5pt);
            \node[below=2pt] at (2.8,0) {$v_m$};

            \draw[thick] (vk) -- (vl);

        \end{scope}

    \end{tikzpicture}
    \caption{Edges between $G_{v_k}$ and $G_{v_{k+1}}$ in $P_n\circ G$ are displayed.}
    \label{Figure 2}
\end{figure}

$(ii)$. Fix an integer $n\geq 3$. Let $V(P_n)=\{v_1,...,v_n\}$ be an enumeration of the set of vertices of $P_n$. In $P_n\circ G$, there are $n$ copies of $G$ and the maximum degree of $P_n\circ G$ is $\Delta(G)+2m$ where $m$ is the order of $G$. 
Let $G_{v_i}$ denote the copy of $G$ with respect to the vertex $v_i\in V(P_n)$  (see Fig. \ref{Figure 2}).
Since $G$  does not contain any universal vertex, we have $m\geq\Delta(G)+2$. Thus, we can split $\Delta(G)+2m+2$ colors into the following disjoint sets:
$S_1=\{a_1,...,a_{\Delta(G)+2}\}$, $S_2=\{b_1,...,b_{\Delta(G)+2}\}$, $S'_{2}=\{b_{\Delta(G)+3},...,b_{m}\}$, $S_3=\{c_1,...,c_{\Delta(G)+2}\}$, $S'_{3}=\{c_{\Delta(G)+3},...,c_{m}\}$.\footnote{If $m=\Delta(G)+2$ then $S'_2=\emptyset$ and $S'_3=\emptyset$.} 
Define a total coloring
$c:V(P_n\circ G)\cup E(P_n\circ G)
\longrightarrow (\bigcup\limits_{i=1}^{3}S_i)\cup S'_2\cup S'_3$ as follows: 

\begin{enumerate}
    \item Since $\chi''_{a}(G)= \Delta(G)+2$, consider an AVD-total coloring of $G_{v_1}$ with colors in $S_1$. 
    The join edges between $G_{v_{1}}$ and $G_{v_{2}}$, which induce a complete bipartite graph $K_{m,m}$, are properly edge colored with $m$ colors in $S_2\cup S'_2$.
    This is possible since $\chi'(K_{m,m})=m$ by Lemma \ref{Lemma 2.5}.
    
    \item Similar to (1), consider 
    an AVD-total coloring of $G_{v_2}$ with colors in $S_3$ and color the edges between
    $G_{v_{2}}$ and $G_{v_{3}}$ using the colors in $S'_3\cup S_1$. 
    
    \item Assign an AVD-total coloring to $G_{v_3}$ using colors from the set $S_2$
    and assign the colors in the set $S'_2\cup S_3$ to the edges between $G_{v_3}$ and $G_{v_4}$.
    
    \item Consider 
    an AVD-total coloring of $G_{v_4}$ with colors in $S_1$ and color the edges between $G_{v_4}$ and $G_{v_5}$ with the colors in the set $S_2\cup S'_3$.

    \item Using the colors in the set $S_3$, consider 
    an AVD-total coloring of $G_{v_5}$
    and use colors in the set $S_1\cup S'_2$ for the edges between $G_{v_5}$ and $G_{v_6}$.

    \item Assign an AVD-total coloring to $G_{v_6}$ using colors from the set $S_2$ and assign the colors in the set $S_3\cup S'_3$ to the edges between $G_{v_6}$ and $G_{v_7}$.

    \item Color the vertices and edges of $G_{v_{7}}$ as in $G_{v_{1}}$, and repeat the previous steps till all the elements of $P_n\circ G$ are colored.
\end{enumerate}

It is clear that the coloring $c$ is a proper total coloring of $P_n\circ G$. 
We show that $c$ is an AVD-total coloring of $P_n\circ G$. 
Let $xy\in E(P_n\circ G)$. 

\textbf{Case (i).} Suppose $x=(v_i,a)\in V(G_{v_i})$ and $y=(v_i,b)\in V(G_{v_i})$ for some $ab\in E(G)$ and $v_{i} \in V(P_n)$.
Since we considered an AVD-total coloring of $G_{v_i}$, $C_{G_{v_i}}(x)\neq C_{G_{v_i}}(y)$.  Moreover, $C_{G_{v_i}}(x), C_{G_{v_i}}(y)\subseteq S_k$ for some $k\in \{1,2,3\}$.
Without loss of generality, let $k=1$. Then
\[
C_{P_n\circ G}(x)\setminus C_{G_{v_i}}(x),\;
C_{P_n\circ G}(y)\setminus C_{G_{v_i}}(y)
\subseteq S_2\cup S'_2\cup S_3 \cup S'_3,
\]
where $S_1 \cap (S_2\cup S'_2\cup S_3 \cup S'_3)=\emptyset$.
Consequently, $C_{P_n\circ G}(x)\neq C_{P_n\circ G}(y)$.

\textbf{Case (ii).} Suppose $x=(v_i,a)\in V(G_{v_i})$ and $y=(v_j,b)\in V(G_{v_j})$ for some $a,b\in V(G)$ and $v_i,v_j\in V(P_n)$ such that $i< j<n$. 
 However, $v_iv_j\in E(P_n)$ since $xy\in E(P_n\circ G)$. Thus, $j=i+1$ as we assumed $i<j$.
By the definition of the total coloring $c$, the elements of $G_{v_i}$ are colored with the colors in $S_k$ for some $k\in\{1,2,3\}$.
Among the incident edges of $x$ in $P_n\circ G$, only the edges of $G_{v_i}$ incident to $x$ are colored with the colors in $S_k$. Since $x$ is also colored with the colors in $S_k$, we obtain $|S_k\cap C_{P_n\circ G}(x)|\leq \Delta(G)+1$.
By the definition of $c$, all the colors in $S_k$ are used to color the edges between $G_{v_{i+1}}$ and $G_{v_{i+2}}$.
Consequently, 
\[|S_k\cap C_{P_n\circ G}(y)|= |S_k| = \Delta(G)+2>|S_k\cap C_{P_n\circ G}(x)|.\] 
Thus, there exists $a\in S_k$ such that $a\in C_{P_n\circ G}(y)$ but  $a\not\in C_{P_n\circ G}(x)$. Hence $C_{P_n\circ G}(x)\neq C_{P_n\circ G}(y)$.

\textbf{Case (iii).} Suppose $x=(v_{n-1},a)\in V(G_{v_{n-1}})$ and $y=(v_n,b)\in V(G_{v_n})$ for some $a,b\in V(G)$. If the elements of $G_{v_n}$ are colored with the colors in $S_k$ for some $k\in\{1,2,3\}$, then similar to the arguments of Case (ii), we have $|S_k\cap C_{P_n\circ G}(y)|\leq \Delta(G)+1$ whereas $|S_k\cap C_{P_n\circ G}(x)|= \Delta(G)+2$. Thus, $C_{P_n\circ G}(x)\neq C_{P_n\circ G}(y)$.

 The other assertions follow directly.
\end{proof}

\begin{remark}\label{Remark 3.2}
If $G$ lacks adjacent vertices of maximum degree (e.g., the star graph $K_{1,k}$ for $k \geq 2$), then by the argument in the paragraph above  
Theorem \ref{Theorem 3.1}, $P_3\circ G$ contains no adjacent vertices of  maximum degree. This explains why the lower bound in Theorem \ref{Theorem 3.1}$(i)$ is not true for $n=3$, and why the assumption that $G$ contains adjacent vertices of maximum degree
is needed to obtain $\Delta(P_3\circ G)+2 \leq \chi''_{a}(P_3\circ G)$.
\end{remark}

\subsection{Deleted lexicographic product of $G$ and $P_n$}
For $n\geq 4$ and $n=2$, from  Proposition \ref{Proposition 2.2}, we can prove that if $G$ has two adjacent vertices of maximum degree, then $\Delta(D_{\mathrm{lex}}(G, P_n))+2 \leq \chi''_{a}(D_{\mathrm{lex}}(G, P_n))$. In the next theorem, we prove the upper bound for a bipartite graph and equality for some classes of graphs.

\begin{thm}\label{Theorem 3.3}
{\em If $G$ is bipartite, then $\chi''_{a}(D_{\mathrm{lex}}(G, P_n))\leq \Delta(D_{\mathrm{lex}}(G, P_n))+2$, $n\geq 3$. The equality holds if $n\geq 4$ and $G$ has two adjacent vertices of maximum degree.}
\end{thm}

\begin{proof}

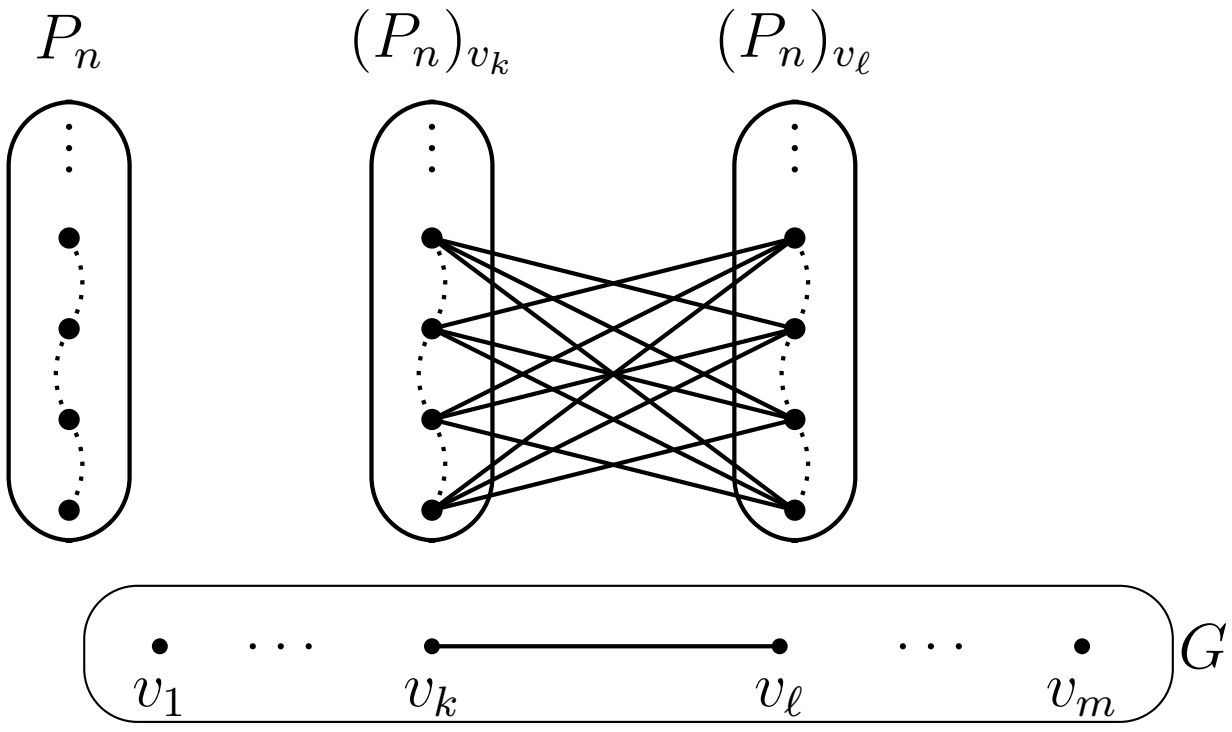
\begin{figure}[ht]
    \centering
    \begin{tikzpicture}[scale=1]

        \draw[thick, rounded corners=12pt] (-3.6,-1.5) rectangle (-2.8,1.4);
        \node at (-3.2,1.8) {$P_n$};

        \node at (-3.2,1.2) {$\vdots$};
        \fill (-3.2,0.5)  circle (2pt) coordinate (P1);
        \fill (-3.2,-0.1) circle (2pt) coordinate (P2);
        \fill (-3.2,-0.7) circle (2pt) coordinate (P3);
        \fill (-3.2,-1.3) circle (2pt) coordinate (P4);

        \draw[dotted,thick] (P1) to[bend left=30] (P2);
        \draw[dotted,thick] (P2) to[bend right=30] (P3);
        \draw[dotted,thick] (P3) to[bend left=30] (P4);

        \draw[thick, rounded corners=12pt] (-1.2,-1.5) rectangle (-0.4,1.4);
        \node at (-0.8,1.8) {$(P_n)_{v_k}$};

        \node at (-0.8,1.2) {$\vdots$};
        \fill (-0.8,0.5)  circle (2pt) coordinate (L1);
        \fill (-0.8,-0.1) circle (2pt) coordinate (L2);
        \fill (-0.8,-0.7) circle (2pt) coordinate (L3);
        \fill (-0.8,-1.3) circle (2pt) coordinate (L4);

        \draw[dotted,thick] (L1) to[bend left=30] (L2);
        \draw[dotted,thick] (L2) to[bend right=30] (L3);
        \draw[dotted,thick] (L3) to[bend left=30] (L4);

        \draw[thick, rounded corners=12pt] (1.2,-1.5) rectangle (2,1.4);
        \node at (1.6,1.8) {$(P_n)_{v_\ell}$};

        \node at (1.6,1.2) {$\vdots$};
        \fill (1.6,0.5)  circle (2pt) coordinate (R1);
        \fill (1.6,-0.1) circle (2pt) coordinate (R2);
        \fill (1.6,-0.7) circle (2pt) coordinate (R3);
        \fill (1.6,-1.3) circle (2pt) coordinate (R4);

        \draw[dotted,thick] (R1) to[bend left=30] (R2);
        \draw[dotted,thick] (R2) to[bend right=30] (R3);
        \draw[dotted,thick] (R3) to[bend left=30] (R4);


        
        \draw[thick] (L1) -- (R2);
        \draw[thick] (L1) -- (R3);
        \draw[thick] (L1) -- (R4);

        \draw[thick] (L2) -- (R1);
        \draw[thick] (L2) -- (R3);
        \draw[thick] (L2) -- (R4);

        \draw[thick] (L3) -- (R1);
        \draw[thick] (L3) -- (R2);
        \draw[thick] (L3) -- (R4);

        \draw[thick] (L4) -- (R1);
        \draw[thick] (L4) -- (R2);
        \draw[thick] (L4) -- (R3);


        \begin{scope}[xshift=0.7cm, yshift=-2.2cm]


            \draw[rounded corners=10pt] (-3.8,-0.5) rectangle (3.4,0.4);
            \node at (3.6,0) {$G$};

            \fill (-3.3,0) circle (1.5pt);
            \node[below=2pt] at (-3.3,0) {$v_1$};

            \node at (-2.5,0) {$\ldots$};

            \fill (-1.5,0) circle (1.5pt) coordinate (vk);
            \node[below=2pt] at (-1.5,0) {$v_k$};

            \fill (0.8,0) circle (1.5pt) coordinate (vl);
            \node[below=2pt] at (0.8,0) {$v_\ell$};

            \node at (1.8,0) {$\ldots$};

            \fill (2.8,0) circle (1.5pt);
            \node[below=2pt] at (2.8,0) {$v_m$};

            \draw[thick] (vk) -- (vl);

        \end{scope}

    \end{tikzpicture}
    \caption{
    Edges between $(P_n)_{v_k}$ and $(P_n)_{v_{\ell}}$ in $D_{\mathrm{lex}}(G,P_n)$ if $v_kv_\ell\in E(G)$.
    }
    \label{Figure 3}
\end{figure}

Let $X$ and $Y$ be the two partite sets of $G$. For each $x\in V(G)$, denote the copy of $P_n$ corresponding to $x$ by
$(P_n)_x$ (see Fig. \ref{Figure 3}). Then
$
\Delta(D_{\mathrm{lex}}(G,P_n))=2+\Delta(G)(n-1)
$.
Let
\[
C=\{a_1,a_2,a_3,a_4\}\cup
\bigcup_{i=1}^{\Delta(G)}C_i,
\]
where the sets $C_1,\ldots,C_{\Delta(G)}$ are pairwise disjoint,
each of cardinality $n-1$, and are also disjoint from
$\{a_1,...,a_4\}$. Thus,
$
|C|=\Delta(G)(n-1)+4=\Delta(D_{\mathrm{lex}}(G,P_n))+2.
$
Since $G$ is bipartite, it is class-I. Hence, there exists a proper
edge coloring
$
f:E(G)\rightarrow\{1,\ldots,\Delta(G)\}.
$
We define a total coloring
$
g:V(D_{\mathrm{lex}}(G,P_n))\cup E(D_{\mathrm{lex}}(G,P_n))\rightarrow C
$ of $D_{\mathrm{lex}}(G,P_n)$
as follows:

\begin{enumerate}
    \item For every $x\in X$, color the vertices of $(P_n)_x$ with
    $a_1$ and $a_2$ in the order $\{a_1,a_2,a_1,a_2...\}$, and color the edges of $(P_n)_x$ with $a_3$ and
    $a_4$ in the order $\{a_4,a_3,a_4,a_3...\}$.

    \item For every $y\in Y$, color the vertices of $(P_n)_y$ with
    $a_3$ and $a_4$ in the order $\{a_3,a_4,a_3,a_4...\}$, and color the edges of $(P_n)_y$ with $a_1$ and
    $a_2$ in the order $\{a_2,a_1,a_2,a_1,...\}$.

    \item Suppose $xy \in E(G)$ and $f(xy) = i$. The join edges between $(P_n)_x$ and $(P_n)_y$ induce a crown graph $H_{n,n} \cong K_{n,n} \setminus M$, where $M$ is a perfect matching of $K_{n,n}$. By Lemma \ref{Lemma 2.5}, we can properly edge color these edges using the colors in $C_i$.
\end{enumerate}

It is straightforward from the construction that $g$ is a proper
total coloring. We show that $g$ is adjacent-vertex-distinguishing.
Pick $xy\in E(D_{\mathrm{lex}}(G,P_n))$. 

\noindent\textbf{Case i).}
Let $x,y\in V((P_n)_a)$ for some $a\in X$. 
The case where $x,y\in V((P_n)_b)$ for some $b\in Y$ is analogous.
Since $n\geq 3$, both $x$ and $y$ cannot be the endpoints of $(P_n)_a$.
If one of $x$ and $y$ is an endpoint while the other is an internal vertex of $(P_n)_a$, then $|C_{(P_n)_a}(x)|\neq |C_{(P_n)_a}(y)|$ since the endpoint sees only one internal path edge while the internal vertex sees two. 
If both $x$ and $y$ are internal vertices of $(P_n)_a$, then 
$x$ and $y$ are colored with different colors; thus, one of $C_{(P_n)_a}(x)$ and $C_{(P_n)_a}(y)$ is $\{a_1,a_3,a_4\}$, while the other is $\{a_2,a_3,a_4\}$.
Thus, in both cases, $C_{(P_n)_a}(x)\neq C_{(P_n)_a}(y)$. 
Moreover,
\[
C_{D_{\mathrm{lex}}(G,P_n)}(x)\setminus C_{(P_n)_a}(x),
\quad
C_{D_{\mathrm{lex}}(G,P_n)}(y)\setminus C_{(P_n)_a}(y)
\subseteq
\bigcup_{i=1}^{\Delta(G)}C_i,
\]
and
$\left(\bigcup_{i=1}^{\Delta(G)}C_i\right)
\cap\{a_1,a_2,a_3,a_4\}=\emptyset$.
Therefore, $C_{D_{\mathrm{lex}}(G,P_n)}(x)\neq C_{D_{\mathrm{lex}}(G,P_n)}(y)$.

\medskip
\noindent\textbf{Case ii).}
Let $x \in V((P_n)_a)$ and $y \in V((P_n)_b)$ for some $a \in X$ and $b \in Y$ with $ab \in E(G)$, such that neither $x$ nor $y$ is an endpoint of its respective path.
Then
$
C_{(P_n)_a}(x)\supseteq\{a_3,a_4\},
$
whereas $C_{(P_n)_b}(y)$ contains at most one of $a_3$ and $a_4$.
So,
$
C_{(P_n)_a}(x)\neq C_{(P_n)_b}(y).
$
Similar to the arguments of Case i),
$
C_{D_{\mathrm{lex}}(G,P_n)}(x)\neq C_{D_{\mathrm{lex}}(G,P_n)}(y).
$

\medskip
\noindent\textbf{Case iii).}
Let $x\in V((P_n)_a)$ and $y\in V((P_n)_b)$ for some $a\in X$ and $b\in Y$ with $ab\in E(G)$, such that both $x$ and $y$ are the endpoints of $(P_n)_a$ and $(P_n)_b$, respectively. By the definition of the deleted lexicographic product, $x$ and $y$ can only be adjacent if they are not the corresponding vertices. Thus, among the paths $(P_n)_a$ and $(P_n)_b$, one of them must be the first vertex and the other must be the last vertex.

\begin{itemize}
    \item \textbf{Subcase iii.a)} Let $x \in V((P_{n})_{a})$ be the first vertex of $(P_n)_a$ and $y\in V((P_n)_b)$ be the last vertex of $(P_n)_b$. 
    From the coloring assignment, $C_{(P_n)_a}(x) \cap \{a_1, a_2, a_3, a_4\} = \{a_1, a_4\}$. 
    If $n$ is even, $C_{(P_n)_b}(y) \cap \{a_1, a_2, a_3, a_4\} = \{a_2, a_4\}$. 
    If $n$ is odd, $C_{(P_n)_b}(y) \cap \{a_1, a_2, a_3, a_4\} = \{a_1, a_3\}$. 
    In both the cases, $C_{(P_n)_a}(x) \neq C_{(P_n)_b}(y)$.
\vspace{2mm}

    \item \textbf{Subcase iii.b)} Let $x \in V((P_{n})_{a})$ be the last vertex of $(P_n)_a$ and $y \in V((P_n)_b)$ be the first vertex of $(P_n)_b$. Then,
    $C_{(P_n)_b}(y) \cap \{a_1, a_2, a_3, a_4\} = \{a_2, a_3\}$. 
    If $n$ is even, $C_{(P_n)_a}(x) \cap \{a_1, a_2, a_3, a_4\} = \{a_2, a_4\}$. 
    If $n$ is odd, $C_{(P_n)_a}(x) \cap \{a_1, a_2, a_3, a_4\} = \{a_1, a_3\}$. 
    In both the cases, $C_{(P_n)_a}(x) \neq C_{(P_n)_b}(y)$.
\end{itemize}

Consequently, by the arguments of Case i), $C_{D_{\mathrm{lex}}(G, P_n)}(x)\neq C_{D_{\mathrm{lex}}(G, P_n)}(y)$.

\medskip
\noindent\textbf{Case iv).}
Suppose that one of $x$ and $y$ is an endpoint and the other an internal vertex of its respective path copy. 
Then, $|C_{(P_n)_a}(x)|\neq |C_{(P_n)_b}(y)|$. Therefore, $C_{(P_n)_a}(x) \neq C_{(P_n)_b}(y)$, which implies $C_{D_{\mathrm{lex}}(G, P_n)}(x)\neq C_{D_{\mathrm{lex}}(G, P_n)}(y)$ by the arguments of Case i).

Thus, $g$ is an AVD--total coloring of $D_{\mathrm{lex}}(G,P_n)$ using
$\Delta(D_{\mathrm{lex}}(G,P_n))+2$ colors. 
\end{proof}

\subsection{Lexicographic product of $G$ and $P_n$}
\begin{thm}\label{Theorem 3.4}
{\em If $G$ is a bipartite graph then $\chi''_a(G\circ P_n)\leq \Delta(G\circ P_n)+3$, $n\geq 4$.}
\end{thm}

\begin{proof}
Let $X,Y$ be the bipartitions of $G$, and use the notation $(P_n)_x$ and $(P_n)_y$ for each $x\in X$ and $y\in Y$, as in the proof of Theorem~\ref{Theorem 3.3}.
Let $V(P_n)=\{v_1,...,v_n\}$. Suppose
\[
C=\{a_1,a_2,a_3,a_4,a_5\}\cup
\bigcup_{i=1}^{\Delta(G)}C_i,
\]
where the sets $C_1,\ldots,C_{\Delta(G)}$ are pairwise disjoint,
each of cardinality $n$, and are also disjoint from
$\{a_1,a_2,a_3,a_4, a_5\}$. Since $\Delta(G\circ P_n)=n\Delta(G)+2$, we have
$|C|=\Delta(G)(n)+5=\Delta(G\circ P_n)+3$.
Since $G$ is bipartite, consider a proper edge coloring
$f:E(G)\rightarrow \{1,\ldots,\Delta(G)\}$ and define a total coloring $\varphi$ of $G\circ P_n$ as follows:

\begin{enumerate}
    \item Let $(P_n)_{v}=(v,v_1)...(v,v_n)$ be the copy of $P_n$ with respect to $v\in V(G)$. For every $x\in X$, define
\[
\varphi(x, v_i)=
\begin{cases}
a_1,&\text{if $i$ is odd},\\
a_2,&\text{if $i$ is even},
\end{cases}
\qquad 1\leq i\leq n,
\]
and
\[
\varphi\big((x,v_i)(x,v_{i+1})\big)=
\begin{cases}
a_4,&\text{if $i$ is odd},\\
a_3,&\text{if $i$ is even},
\end{cases}
\qquad 1\leq i\leq n-1.
\]

For every $y\in Y$, define
\[
\varphi(y,v_i)=
\begin{cases}
a_3,&\text{if $i$ is odd},\\
a_4,&\text{if $i$ is even},
\end{cases}
\qquad 1\leq i\leq n,
\]
and
\[
\varphi\big((y,v_i)(y,v_{i+1})\big)=
\begin{cases}
a_5,&\text{if $i=1$ or $i=n-1$,}\\
a_1,&\text{if $2\leq i\leq n-2$ and $i$ is even},\\
a_2,&\text{if $2\leq i\leq n-2$ and $i$ is odd}.
\end{cases}
\]

\item If $xy\in E(G)$ and $f(xy)=i$, 
the edges between
$(P_n)_x$ and $(P_n)_y$ induce a complete bipartite graph
$K_{n,n}$.
Since $\chi'(K_{n,n})=n$, we properly edge color the join edges between $(P_n)_x$ and $(P_n)_y$ with the colors in $C_i$.
\end{enumerate}

By the construction, $\varphi$ is a proper total coloring. 
Let $uv\in E(G\circ P_n)$.

\noindent\textbf{Case i).}
If $u,v\in V((P_n)_a)$ for some $a\in X$, then, by the arguments of Case i) in the proof of Theorem \ref{Theorem 3.3}, 
$C_{(G\circ P_n)}(u)\neq C_{(G\circ P_n)}(v)$.

\noindent\textbf{Case ii).}
Let $u,v\in V((P_n)_b)$ for some $b\in Y$.
Since $n\geq 3$, both $u$ and $v$ cannot be the endpoints of $(P_n)_b$.
If one of $u$ and $v$ is an endpoint while the other is an internal vertex of $(P_n)_b$, then $|C_{(P_n)_b}(u)|\neq |C_{(P_n)_b}(v)|$.
Assume that both $u$ and $v$ are internal vertices of $(P_n)_b$. Now,
\[
C_{(P_n)_b}((b,v_2))=\{a_1,a_4,a_5\},
\]
\[
C_{(P_n)_b}((b,v_{n-1}))=
\begin{cases}
\{a_1,a_3,a_5\},&\text{if $n$ is even},\\
\{a_2,a_4,a_5\},&\text{if $n$ is odd},
\end{cases}
\]
and, for $3\leq i\leq n-2$,
\[
C_{(P_n)_b}((b,v_i))=
\begin{cases}
\{a_1,a_2,a_3\},&\text{if $i$ is odd},\\
\{a_1,a_2,a_4\},&\text{if $i$ is even}.
\end{cases}
\]
Thus, $C_{(P_n)_b}(u)\neq C_{(P_n)_b}(v)$ in all cases.  
Since the colors on the join edges belong to
$\bigcup\limits_{i=1}^{\Delta(G)}C_i$, which is disjoint from
$\{a_1,a_2,a_3,a_4,a_5\}$, it follows that
$C_{(G\circ P_n)}(u)\neq C_{(G\circ P_n)}(v)$.

\noindent\textbf{Case iii).} Let $u\in V((P_n)_a)$ and $v\in V((P_n)_b)$ for some $a\in X$ and $b\in Y$ such that $ab\in E(G)$. 
\begin{itemize}
    \item[] \textit{Subcase (a):} If one of $u$ and $v$ is an endpoint while the other is an internal vertex of their respective copies, then $|C_{(P_n)_a}(u)|\neq |C_{(P_n)_b}(v)|$. 
    
    \item[] \textit{Subcase (b):} Let $u$ and $v$ be the endpoints of their respective copies. Then, 
    depending on the parity of $n$,
    $C_{(P_n)_a}(u)\in\{\{a_1,a_4\},\{a_2,a_4\}\}$ or $\{\{a_1,a_4\},\{a_1,a_3\}\}$, and $C_{(P_n)_b}(v)\in\{\{a_3,a_5\},\{a_4,a_5\}\}$ or $\{\{a_3,a_5\}\}$.

    \item[] \textit{Subcase (c):} Suppose that both $u$ and $v$ are internal vertices of their respective copies.
    Then, $C_{(P_n)_b}(v)\in \{\{a_1,a_4,a_5\},\{a_1,a_3,a_5\},
\{a_2,a_4,a_5\},\{a_1,a_2,a_3\},\{a_1,a_2,a_4\}\}$ whereas $C_{(P_n)_a}(u)\in \{\{a_1,a_3, a_4\},\{a_2,a_3,a_4\}\}$.
\end{itemize}

In all the above subcases, $C_{(P_n)_a}(u)\neq C_{(P_n)_b}(v)$. Similar to the arguments of Case ii), $C_{(G\circ P_n)}(u)\neq C_{(G\circ P_n)}(v)$.

Thus, $\varphi$ is an AVD--total coloring of $G\circ P_n$ using
$\Delta(G\circ P_n)+3$ colors. 
\end{proof}

From the above theorem and  Proposition \ref{Proposition 2.1}, if $G$ is a bipartite graph that has two adjacent vertices of maximum degree, then for any integer $n\geq 4$, $ \Delta(G\circ P_n)+2 \leq \chi''_a(G\circ P_n) \leq \Delta(G\circ P_n)+3$.

\section{Lexicographic product of a graph and even cycle}

\begin{thm}\label{Theorem 4.1}
    {\em If $m\geq 3$ is even and $G$ is a graph of order $n\geq 3$ that satisfies Conjecture \ref{Conjecture 1.2}, then $C_m\circ G$ is AVD-Type 2 or AVD-Type 3.
}
\end{thm}

\begin{proof}
By Proposition \ref{Proposition 2.1}, $\Delta(C_m\circ G)+2\leq \chi''_{a}(C_m\circ G)$ since $C_m$ has two adjacent vertices of maximum degree. We show that $\chi''_{a}(C_m\circ G)\leq \Delta(C_m\circ G)+3$.
In $C_m\circ G$, there are $m$ copies of $G$, and the maximum degree of
$C_m\circ G$ is $\Delta(G)+2n$.
Let $\{v_1,\ldots,v_m\}$ be the vertices of $C_m$ and $G_{v_i}$ denote
the copy of $G$ corresponding to $v_i$.
We divide $\Delta(G)+2n+3$ colors into the following disjoint sets:
\[
S_1=\{a_1,\ldots,a_{\Delta(G)+3}\},\qquad
S_2=\{b_1,\ldots,b_n\},\qquad
S_3=\{c_1,\ldots,c_n\}.
\]

Define a proper total coloring $f$ of $C_m\circ G$ as follows:

\begin{enumerate}
    \item Color the elements of $G_{v_1}$ with colors from $S_1$ such that
    the coloring is AVD-total.

    \item Let $u_1,\ldots,u_n$ be the vertices of $G_{v_1}$.
    Since $|S_1|=\Delta(G)+3$, there are at least two colors of $S_1$ missing at $u_j$ for each $1\leq j\leq n$. Let $m^1_{u_j}$ and $m^2_{u_j}$ be two missing colors of $u_j$.

    \item Assign $m^1_{u_j}$ to the edges joining the corresponding vertices
    of $G_{v_1}$ and $G_{v_{2}}$, and assign $m^2_{u_j}$ to the edges
    joining the corresponding vertices of $G_{v_1}$ and $G_{v_{m}}$,
    where $v_{2}$ and $v_{m}$ are the neighbors of $v_1$ in $C_m$.

    \item 
    Let $B(G_{v_1},G_{v_2})\cong K_{n,n}$ be the bipartite
graph with partitions $V(G_{v_1})$ and $V(G_{v_2})$.
By Lemma \ref{Lemma 2.6}, there exists a proper $n$-edge coloring
$\psi$ of $B(G_{v_1},G_{v_2})$ using the colors in $S_2$,
such that the edges of a perfect matching $M$ of $B(G_{v_1},G_{v_2})$ receive
pairwise distinct colors. We may assume that $M$ consists
of the edges joining the corresponding vertices of $G_{v_1}$
and $G_{v_2}$. For each $u\in V(G_{v_1})$, let $u'$
be its corresponding vertex in $G_{v_2}$. Assign
$f(u')=\psi(uu')$ and define
$f(e)=\psi(e)$ for every
$e\in E(B(G_{v_1},G_{v_2}))\setminus M$.

    \item Color the edges of $G_{v_2}$ so that the resulting edge coloring is identical to that of $G_{v_1}$.
    
    \item Color the elements of $G_{v_3}$ in exactly the same manner as those of $G_{v_1}$ with colors from $S_1$.
    Furthermore, similar to $G_{v_1}$, if 
    $m_{u_i}^1$ and $m_{u_i}^2$ are the missing colors of 
    $u_i\in V(G_{v_3})$ as considered in (2), then assign
    $m_{u_i}^2$ to the corresponding edge between $G_{v_3}$ and $G_{v_2}$ and
    assign
    $m_{u_i}^1$ to the corresponding edge between $G_{v_3}$ and $G_{v_4}$.
    
    \item 
    Similar to (4), let $B(G_{v_2},G_{v_3})\cong K_{n,n}$
be the bipartite graph with partitions
$V(G_{v_2})$ and $V(G_{v_3})$. By Lemma \ref{Lemma 2.6}, there exists a proper $n$ edge coloring $\psi$ of $B(G_{v_2},G_{v_3})$, using $n$ colors from $S_3$, such that
    $B(G_{v_2},G_{v_3})$ has a perfect matching $M$ with $n$ distinct colors.
    Without loss of generality, assume $M$ as the collection of edges joining the corresponding vertices of $G_{v_2}$ and $G_{v_3}$ and define $f(e)=\psi(e)$ for every $e\in E(B(G_{v_2},G_{v_3}))\backslash M$.

    \item The above construction is repeated alternately around the cycle, with the non-corresponding edges between $G_{v_i}$ and $G_{v_{i+1}}$ colored from $S_2$ when $i$ is odd and from $S_3$ when $i$ is even.
    \item By Lemma \ref{Lemma 2.6}, there exists a proper
$n$-edge coloring $\psi$ of $B(G_{v_m},G_{v_1})$
using the colors in $S_3$, such that the edges of a perfect
matching $M$ receive pairwise distinct colors. We may assume
that $M$ consists of the edges joining the corresponding
vertices of $G_{v_m}$ and $G_{v_1}$. Define
$f(e)=\psi(e)$ for every $e\in E(B(G_{v_m},G_{v_1}))\backslash M$.
\end{enumerate}

\begin{claim}\label{Claim 4.2}
{\em The coloring $f$ is an AVD--total coloring of $C_m\circ G$.}
\end{claim}

\textit{Proof:}
Let $xy\in E(C_m\circ G)$. In all the following cases, $C_{C_m\circ G}(x)\neq C_{C_m\circ G}(y)$.

\vspace{0.5em}
\noindent\textbf{Case i).}
Suppose that $x,y\in V(G_{v_i})$, where $i$ is odd and $x\neq y$. Then
$C_{C_m\circ G}(x)\cap S_2=S_2\backslash f(x')$ where $x'$ is the corresponding vertex of $x$ in $G_{v_{i+1}}$ and $C_{C_m\circ G}(y)\cap S_2=S_2\backslash f(y')$ where $y'$ is the corresponding vertex of $y$ in $G_{v_{i+1}}$.
By the definition of $f$, $S_2\backslash f(x')\neq S_2\backslash f(y')$ (see (4)). 
Thus,
\[
C_{C_m\circ G}(x)\cap S_2
\neq
C_{C_m\circ G}(y)\cap S_2.
\]

\vspace{0.5em}
\noindent\textbf{Case ii).}
Suppose that $x,y\in V(G_{v_i})$, where $i$ is even.
Let $x'$ and $y'$ be the corresponding vertices of $x$ and
$y$ in $G_{v_{i+1}}$, respectively. Let $E_x$ and $E_y$
denote the sets of edges joining $x$ and $y$, respectively,
to the vertices of $G_{v_{i+1}}$. By the construction of $f$,
using Lemma \ref{Lemma 2.6}, the colors assigned to the edges
in $E_x\setminus\{xx'\}$ and
$E_y\setminus\{yy'\}$ are distinct as sets
(see Steps (7)--(9)). Thus,
\[
C_{C_m\circ G}(x)\cap S_3
=f(E_x\setminus\{xx'\})
\neq f(E_y\setminus\{yy'\})
=C_{C_m\circ G}(y)\cap S_3.
\]

\vspace{0.5em}
\noindent\textbf{Case iii).}
Suppose that $x\in V(G_{v_i})$ and $y\in V(G_{v_{i+1}})$ are corresponding vertices where $i$ is odd. Let
$\deg_{G_{v_i}}(x)$ and $\deg_{G_{v_{i+1}}}(y)$ denote the degrees of $x$ and $y$ in $G_{v_i}$ and $G_{v_{i+1}}$, respectively. Since $x$ and $y$ are corresponding vertices, we have
$
\deg_{G_{v_i}}(x)=\deg_{G_{v_{i+1}}}(y).
$
On the other hand,
\[
\left|C_{C_m\circ G}(x)\cap S_1\right|
=\deg_{G_{v_i}}(x)+1+2\neq \deg_{G_{v_{i+1}}}(y)+2=\left|C_{C_m\circ G}(y)\cap S_1\right|.
\]
Hence,
$
C_{C_m\circ G}(x)\neq C_{C_m\circ G}(y).
$ Similar arguments work if $i$ is even.
\vspace{0.5em}

\noindent\textbf{Case iv).}
Suppose $x\in V(G_{v_i})$ and $y\in V(G_{v_{i+1}})$ are not corresponding vertices.

\begin{itemize}
    \item[] \textit{Subcase (a):} 
    If $i$ is odd, then one of
$\left|C_{C_m\circ G}(x)\cap S_2\right|$ and
$\left|C_{C_m\circ G}(y)\cap S_2\right|$
is $n$ and the other is $n-1$.
    \item[] \textit{Subcase (b):}
Suppose that $i$ is even. Let $e_x$ and $e_y$ be the
edges joining $x$ and $y$ to their respective corresponding
vertices in $G_{v_{i+1}}$ and $G_{v_i}$, respectively.
Since $x$ and $y$ are not
corresponding vertices, $e_x$ and $e_y$ are distinct.
Let $E_x$ and $E_y$ denote the sets of edges joining $x$
to the vertices of $G_{v_{i+1}}$ and $y$ to the vertices
of $G_{v_i}$, respectively. 
By the construction of $f$, using Lemma \ref{Lemma 2.6}, the colors assigned to the
edges in $E_x\setminus\{e_x\}$ and
$E_y\setminus\{e_y\}$ are distinct as sets  (see Steps (7)-(9)). Thus,
\[
C_{C_m\circ G}(x)\cap S_3
=f(E_x\setminus\{e_x\})
\ne f(E_y\setminus\{e_y\})
=C_{C_m\circ G}(y)\cap S_3.
\]
\end{itemize}
Hence, $C_{C_m\circ G}(x)\ne C_{C_m\circ G}(y)$ in both the subcases. This concludes the proof of Claim \ref{Claim 4.2}.
\end{proof}

\begin{thm}\label{Theorem 4.3}
{\em Let $G$ be a bipartite graph and let $n \geq 4$ be even. Then
$\chi''_a(G \circ C_n) \leq \Delta(G \circ C_n) + 2$. The equality holds if $G$ has two adjacent vertices of maximum
degree.}
\end{thm}

\begin{proof}
Let $X$ and $Y$ be the two partite sets of $G$. For each $x \in V(G)$, denote the copy of $C_n$ corresponding to $x$ by $(C_n)_x$.
We have
$\Delta(G \circ C_n) = 2 + n\Delta(G)$.
Let
\[
C = \{a_1, a_2, a_3, a_4\} \cup \bigcup_{i=1}^{\Delta(G)} C_i,
\]
where $C_1, \ldots, C_{\Delta(G)}$ are pairwise disjoint sets, each containing $n$ colors, and are disjoint from $\{a_1, a_2, a_3, a_4\}$. Thus,
$|C| = n\Delta(G) + 4 = \Delta(G \circ C_n) + 2$.
Since $G$ is bipartite, there exists a proper edge coloring
$f : E(G) \longrightarrow \{1, \ldots, \Delta(G)\}$.
Define a total coloring $g$ of $G \circ C_n$ as follows:
\begin{enumerate}
    \item For every $x \in X$, color the vertices of $(C_n)_x$ alternately with $a_1, a_2$, and color its edges alternately with $a_3, a_4$.
    \item For every $y \in Y$, color the vertices of $(C_n)_y$ alternately with $a_3, a_4$, and color its edges alternately with $a_1, a_2$.
    \item If $xy \in E(G)$ and $f(xy) = i$, we properly edge color the edges between $(C_n)_x$ and $(C_n)_y$ using the colors in $C_i$.
\end{enumerate}

By construction, the coloring $g$ is a proper total coloring of $G\circ C_n$. We show that if $uv\in E(G\circ C_n)$, then 
$C_{G\circ C_n}(u)\neq C_{G\circ C_n}(v)$.
Let $uv\in E(G\circ C_n)$.

\medskip
\noindent\textbf{Case 1.} Let $u v \in E((C_n)_x)$ for some $x \in X$.
Since $n$ is even, every vertex of $(C_n)_x$ is incident with edges of both colors used on its edges. 
Moreover, one of
$C_{(C_n)_x}(u)$ and $C_{(C_n)_x}(v)$ is
$\{a_1,a_3,a_4\}$, while the other is
$\{a_2,a_3,a_4\}$.
Hence, $C_{(C_n)_x}(u)\neq C_{(C_n)_x}(v)$.
Since the colors on the join edges belong to
$\bigcup_{i=1}^{\Delta(G)}C_i$, which is disjoint from
$\{a_1,...,a_4\}$, it follows that
$
C_{G\circ C_n}(u)\neq C_{G\circ C_n}(v)$.
Similar arguments work if $u v \in E((C_n)_x)$ for some $x \in Y$.

\medskip

\noindent\textbf{Case 2.}
Let $u\in V((C_n)_x)$ and $v\in V((C_n)_y)$ for some
$x\in X, y\in Y$, and $xy\in E(G)$. Then
$C_{(C_n)_x}(u)\supseteq\{a_3,a_4\}$,
whereas $C_{(C_n)_y}(v)$ contains at most one of $a_3$ and $a_4$.
Consequently,
$
C_{(C_n)_x}(u)\neq C_{(C_n)_y}(v).
$
Similar to the arguments of Case 1, $C_{(G\circ C_{n})}(u)\neq C_{(G\circ C_{n})}(v)$.

Thus, $g$ is an AVD--total coloring of $G\circ C_n$ using
$\Delta(G\circ C_n)+2$ colors. 
Furthermore, if $G$ has two adjacent vertices of maximum degree, then by Proposition \ref{Proposition 2.1}, $\chi''_a(G \circ C_n) = \Delta(G \circ C_n) + 2$.
\end{proof}
\section{Lexicographic product of a graph and complete bigraphs}

\begin{thm}\label{Theorem 5.1}
{\em If $G$ is a bipartite graph and $r,s\geq 2$, then
$\chi''_a(G\circ K_{r,s})
\leq \Delta(G\circ K_{r,s})+3$. Moreover, $\chi''_a(G\circ K_{r,s})\in \{\Delta(G\circ K_{r,s})+2,
\Delta(G\circ K_{r,s})+3\}$ if $G$ has two adjacent vertices of maximum degree.
}
\end{thm}

\begin{proof}
By Proposition \ref{Proposition 2.1}, $\Delta(G\circ K_{r,s})+2\leq \chi''_a(G\circ K_{r,s})$ if $G$ has two adjacent vertices of maximum degree.
It suffices to show $\chi''_a(G\circ K_{r,s})
\leq \Delta(G\circ K_{r,s})+3$ if $G$ is bipartite. Without loss of generality, assume $r\leq s$.
Let $X$ and $Y$ be the bipartitions of $G$. For each
$x\in V(G)$, denote the copy of $K_{r,s}$ corresponding to $x$
by $(K_{r,s})_x$. Let $A_x$ and $B_x$ denote the two partite
sets of $(K_{r,s})_x$, where $|A_x|=r$ and $|B_x|=s$,
respectively. We have
$
\Delta(G\circ K_{r,s})=(r+s)\Delta(G)+s.
$
Since $G$ is bipartite, there exists a proper edge coloring
$f:E(G)\rightarrow\{1,\ldots,\Delta(G)\}$.

\medskip
\noindent
\textbf{Case 1. $r<s$.}
Let
$S=\{a_1,a_2,a_3,a_4\}\cup E$,
where $|E|=s-1$ and $E\cap \{a_1,...,a_4\}=\emptyset$.
Let
\[
C=S\cup\bigcup_{i=1}^{\Delta(G)}C_i,
\]
where $C_1,\ldots,C_{\Delta(G)}$ are pairwise disjoint
sets, each containing $r+s$ colors, and are disjoint
from $S$. Thus,
$
|C|
=\Delta(G\circ K_{r,s})+3.
$
Define a total coloring $\phi$ of $G\circ K_{r,s}$ as
follows:

\begin{itemize}
    \item For $x\in X$, color every vertex of $A_x$ with $a_1$, color every vertex of $B_x$ with $a_2$, and properly edge color $(K_{r,s})_x$
    using the $s$ colors in $\{a_3\}\cup E$ since $\chi'(K_{r,s})=\max\{r,s\}=s$.

    \item For $y\in Y$, color every vertex of $A_y$ with $a_3$, color every vertex of $B_y$ with $a_4$, and properly edge color $(K_{r,s})_y$
    using the $s$ colors in $\{a_2\}\cup E$.

    \item If $xy\in E(G)$ and $f(xy)=i$, properly edge color
    the edges between $(K_{r,s})_x$ and $(K_{r,s})_y$,
    which induce a complete bipartite graph $K_{r+s,r+s}$, using the colors in $C_i$.
\end{itemize}

By construction, $\phi$ is a proper total coloring.
Let $uv\in E(G\circ K_{r,s})$.

Case (A): Suppose that $u,v\in V((K_{r,s})_x)$ for some $x\in X\cup Y$. Without loss of generality, assume $x\in X$.
Since $r<s$, we obtain $C_{(K_{r,s})_x}(u)\neq C_{(K_{r,s})_x}(v)$. The colors on the join edges belong to
$\bigcup_{i=1}^{\Delta(G)}C_i$, which is disjoint from
$\{a_1,...,a_4\}$. Therefore,
$C_{(G\circ K_{r,s})}(u)\neq C_{(G\circ K_{r,s})}(v)$.

Case (B): Suppose that
$u\in V((K_{r,s})_x)$ and
$v\in V((K_{r,s})_y)$, where $x\in X$, $y\in Y$, and
$xy\in E(G)$.
Then, $C_{(K_{r,s})_x}(u)\neq C_{(K_{r,s})_y}(v)$. 
Similar to the arguments of Case (A), $C_{(G\circ K_{r,s})}(u)\neq C_{(G\circ K_{r,s})}(v)$.

Therefore, $\phi$ is an AVD total coloring of
$G\circ K_{r,s}$ using
$\Delta(G\circ K_{r,s})+3$ colors.

\medskip
\noindent
\textbf{Case 2. $r=s\geq 2$.}
Let
$S=\{a_1,a_2,a_3,a_4\}\cup E$,
where $|E|=s-1$ and $E\cap \{a_1,...,a_4\}=\emptyset$. Pick
$E_1,E_2\subseteq E$ such that $|E_1|=|E_2|=s-2$.
Define a total coloring $\phi$ of $G\circ K_{r,s}$ as
follows:

\begin{itemize}
    \item For $x\in X$, color every vertex of $A_x$ with $a_1$, color every vertex of $B_x$ with $a_2$, and properly edge color $(K_{r,s})_x$
    using the $s$ colors in $\{a_3,a_4\}\cup E_1$.

    \item For $y\in Y$, color every vertex of $A_y$ with $a_3$, color every vertex of $B_y$ with $a_4$, and properly edge color $(K_{r,s})_y$
    using the $s$ colors in $\{a_1, a_2\}\cup E_2$.

    \item If $xy\in E(G)$ and $f(xy)=i$, properly edge color
    the edges between $(K_{r,s})_x$ and $(K_{r,s})_y$,
    which induce a complete bipartite graph $K_{r+s,r+s}$, using the colors in $C_i$.
\end{itemize}

Then, $\phi$ is a proper total coloring. Moreover, the following holds:
\[
\begin{array}{ll}
C_{(K_{s,s})_x}(u)=\{a_1,a_3,a_4\}\cup E_1,
&u\in A_x, x\in X\\[2mm]
C_{(K_{s,s})_x}(v)=\{a_2,a_3,a_4\}\cup E_1,
&v\in B_x, x\in X\\[2mm]
C_{(K_{s,s})_y}(u)=\{a_1,a_2,a_3\}\cup E_2,
&u\in A_y, y\in Y\\[2mm]
C_{(K_{s,s})_y}(v)=\{a_1,a_2,a_4\}\cup E_2,
&v\in B_y, y\in Y.
\end{array}
\]
Following the arguments of Case 1, $\phi$ is an AVD total coloring. This completes
the proof.
\end{proof}

\begin{thm}\label{Theorem 5.2}
{\em Fix $r,s\geq 2$. If $H$ is AVD-Type 1, then $K_{r,s}\circ H$ is AVD-Type 1 if $r\neq s$ and $K_{r,s}\circ H$ satisfies Conjecture \ref{Conjecture 1.2} if $r=s$.} 
\end{thm}

\begin{proof}
Without loss of generality, assume $r\leq s$. Let $A=\{x_1,...,x_r\}$ and $B=\{y_1,...,y_s\}$ be the bipartitions of $K_{r,s}$.
For each $x\in V(K_{r,s})$, denote the copy of $H$ corresponding
to $x$ by $H_x$. 

\textbf{Case 1. $r=s$.}
Since $K_{s,s}$ is a balanced bipartite
graph with a perfect matching and $H$ is a Type 1 graph, the
result follows from Lemma \ref{Lemma 2.4}.

\textbf{Case 2. $r< s$.} 
Let $|V(H)|=n$. Since $H$ is AVD-Type 1, it has
an AVD-total coloring $g:E(H)\cup V(H)\rightarrow S$ using $\Delta(H)+1$ colors.
Since $\chi'(K_{r,s})=s$, we properly edge color $K_{r,s}$ with $s$ colors, say
$f:E(K_{r,s})\to\{1,\ldots,s\}$. Let
\[
C=S\cup\bigcup_{i=1}^{s}C_i,
\]
where $C_1,\ldots,C_s$ are pairwise disjoint sets, each containing
$n$ colors, and are disjoint from $S$. Thus,
$|C|=\Delta(H)+1+sn=\Delta(K_{r,s}\circ H)+1$.
Define a total coloring $\varphi$ of $K_{r,s}\circ H$ as follows:
\begin{itemize}
    \item For each $x\in V(K_{r,s})$, color the copy $H_x$ using
    the coloring $g$.
    \item If $xy\in E(K_{r,s})$ and $f(xy)=i$, properly edge color
    the edges between $H_x$ and $H_y$, which induce a $K_{n,n}$, using all the colors in $C_i$. 
\end{itemize}
Clearly, $\varphi$ is a proper total coloring. Let
$uv\in E(K_{r,s}\circ H)$.
If $u,v\in V(H_x)$ for some $x\in V(K_{r,s})$, then $C_{H_x}(u)\neq C_{H_x}(v)$ since $g$ is an AVD-total coloring of $H$. Otherwise, $u\in V(H_x)$ and $v\in V(H_y)$ for some $xy\in E(K_{r,s})$; since $r\neq s$, $u$ and $v$ are incident to different numbers of join edges (namely $sn$ and $rn$). In either case, $C_{K_{r,s}\circ H}(u)\neq C_{K_{r,s}\circ H}(v)$ since the colors on the join edges are disjoint from $S$.
Therefore, $\varphi$ is an AVD-total coloring using
$\Delta(K_{r,s}\circ H)+1$ colors. 
\end{proof}

\begin{remark}\label{Remark 5.3}
The arguments in the proof of Theorem \ref{Theorem 5.2} show that if $H$ is AVD-Type $k$, then 
$\chi''_{a}(K_{r,s}\circ H)\leq \Delta(K_{r,s}\circ H)+k$
whenever $r\ne s$ for $k\in\{2,3\}$.
\end{remark}

\section{Indu--Bala product}

We define $D_G(u) = \{f(uw) : uw \in E(G)\}$ for any $u\in V(G)$ if $f$ is a proper total coloring of $G$.

\begin{thm}\label{Theorem 6.1}
    {\em Let $G_1$ and $G_2$ be graphs of order $m$ and $n$ respectively such that
    \begin{enumerate}
        \item $n>m+1$,
        \item $\Delta(G_1)>\Delta(G_2)$,
        \item $G_1$ satisfies Conjecture \ref{Conjecture 1.1}.   
    \end{enumerate}
    Then, $G=G_1\blacktriangledown G_2$ satisfies Conjecture \ref{Conjecture 1.2}.}
\end{thm}

\begin{proof}
Let $H_1$ be the first copy of $G_1 \vee G_2$ and $H_2$ be the second copy of $G_1 \vee G_2$. Let $G_1'$ and $G_2'$ denote the copies of $G_1$ and $G_2$ in $H_2$. 
Let $V(G_1)=\{v_1,...,v_m\}$, $V(G_2)=\{u_1,...,u_n\}$, $V(G'_1)=\{v'_1,...,v'_m\}$ and $V(G'_2)=\{u'_1,...,u'_n\}$ be the set of vertices of $G_1, G_2, G'_1$ and $G'_2$ respectively (see Fig. \ref{Figure 4}). 
We note that $\Delta(G)=\max\{\Delta(G_1)+n,\ \Delta(G_2)+m+1\}=\Delta(G_1)+n.$

\begin{figure}[ht]
    \centering
    \begin{tikzpicture}[scale=1.6]

        \draw[thick, dashed, gray!80, rounded corners=14pt]
            (-4.4,-1.05) rectangle (-0.6,0.9);

        \draw[thick, dashed, gray!80, rounded corners=14pt]
            (0.6,-1.05) rectangle (4.4,0.9);

        \draw[thick, rounded corners=10pt]
            (-4.1,-0.65) rectangle (-3.1,0.65);
        \node[below=2pt] at (-3.6,-0.6) {$G_1$};

        \node[below=2pt] at (-2.3,0.9) {$H_1=G_1\vee G_2$};

        \draw[thick, rounded corners=10pt]
            (-1.5,-0.65) rectangle (-0.9,0.69);
        \node[below=2pt] at (-1.2,-0.6) {$G_2$};

        \draw[thick, rounded corners=10pt]
            (0.9,-0.65) rectangle (1.5,0.69);
        \node[below=2pt] at (1.2,-0.6) {$G_2'$};
        \node[below=2pt] at (2.3,0.9) {$H_2=G'_1\vee G'_2$};

        \draw[thick, rounded corners=10pt]
            (3.1,-0.65) rectangle (4.1,0.65);
        \node[below=2pt] at (3.6,-0.6) {$G_1'$};

        \fill (-3.6,0.42) circle (2pt) coordinate (U1);
        \fill (-3.6,-0.42) circle (2pt) coordinate (Um);
        \node[left=3pt] at (U1) {$v_1$};
        \node[left=3pt] at (Um) {$v_m$};
        \node at (-3.6,0.06) {$\vdots$};

        \fill (-1.2,0.3) circle (2pt) coordinate (V1);
        \fill (-1.2,-0.25) circle (2pt) coordinate (Vn);
        \node[above=1pt] at (V1) {$u_1$};
        \node[below=1pt] at (Vn) {$u_n$};
        \node at (-1.2,0.09) {$\vdots$};

        \fill (1.2,0.3) circle (2pt) coordinate (V1p);
        \fill (1.2,-0.25) circle (2pt) coordinate (Vnp);
        \node[above=1pt] at (V1p) {$u_1'$};
        \node[below=1pt] at (Vnp) {$u_n'$};
        \node at (1.2,0.09) {$\vdots$};

        \fill (3.6,0.42) circle (2pt) coordinate (U1p);
        \fill (3.6,-0.42) circle (2pt) coordinate (Ump);
        \node[right=3pt] at (U1p) {$v_1'$};
        \node[right=3pt] at (Ump) {$v_m'$};
        \node at (3.6,0.06) {$\vdots$};

        \draw[thick] (U1) -- (V1);
        \draw[thick] (U1) -- (Vn);
        \draw[thick] (Um) -- (V1);
        \draw[thick] (Um) -- (Vn);

        \draw[thick] (V1) -- (V1p);
        \draw[thick] (Vn) -- (Vnp);

        \draw[thick] (V1p) -- (U1p);
        \draw[thick] (V1p) -- (Ump);
        \draw[thick] (Vnp) -- (U1p);
        \draw[thick] (Vnp) -- (Ump);

    \end{tikzpicture}
    \caption{The Indu--Bala product $G_1 \blacktriangledown G_2$.}
    \label{Figure 4}
\end{figure}
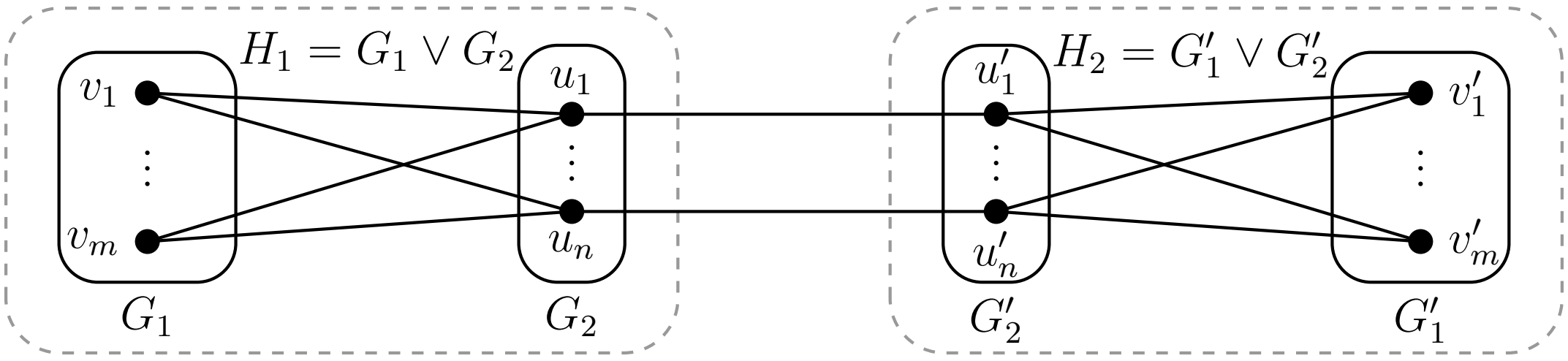

Consider a Latin square $M=[m_{i,j}]$ of order $n+1$ as in Lemma \ref{Lemma 2.3} and let $M'$ consist of the first $m$ rows and $n$ columns of $M$ (see Fig. \ref{Figure 5}).
We define

\[g_1(x)=\begin{cases}
m_{i,j}, & x=v_i u_j, 1\leq i\leq m, 1\leq j\leq n \\[2mm]
m_{m+1,j}, & x=u_j, 1\leq j\leq n.
\end{cases}\]

\begin{figure}[H]
\centering
\renewcommand{\arraystretch}{0.9}
\[
M = 
\begin{NiceArray}{*{6}{c}}[hvlines]
\Block[draw,line-width=1.5pt]{5-5}{}
m_{1,1} & \dots & m_{1,j} & \dots & m_{1,n} & m_{1,n+1} \\
\vdots & \vdots & \vdots & \vdots & \vdots & \vdots \\
m_{i,1} & \dots & m_{i,j} & \dots & m_{i,n} & m_{i,n+1} \\
\vdots & \vdots & \vdots & \vdots & \vdots & \vdots \\
m_{m,1} & \dots & m_{m,j} & \dots & m_{m,n} & m_{m,n+1} \\
\colorbox{gray!30}{$m_{m+1,1}$} & \dots & \colorbox{gray!30}{$m_{m+1,j}$} & \dots & \colorbox{gray!30}{$m_{m+1,n}$} & m_{m+1,n+1} \\
\vdots & \vdots & \vdots & \vdots & \vdots & \vdots \\
m_{n+1,1} & \dots & m_{n+1,j} & \dots & m_{n+1,n} & m_{n+1,n+1}
\end{NiceArray}
\]
\vspace{-4mm}
\captionsetup{width=\textwidth}
\caption{
\em The highlighted entries in row $m+1$ are assigned to the vertices $u_j$'s.
}
\label{Figure 5}
\end{figure}

Consider the complete bipartite graph $B(H_1)$ with bipartitions $V(G_1)$ and $V(G_2)$, which is a subgraph of $H_1$.
Let $C=\{1,...,n+1\}$ be the set of entries of $M$. 

\begin{claim}\label{Claim 6.2}
{\em The following holds:
\begin{enumerate}
    \item No two adjacent edges in $B(H_1)$ receive the same color. 
    \item Each vertex $u_i$ receives a color distinct from its incident edges in $B(H_1)$. 
    \item 
    $D_{B(H_1)}(v_i)\neq D_{B(H_1)}(v_j)$
    and
    $C_{B(H_1)}(u_i)\neq C_{B(H_1)}(u_j)$ for any  $i\neq j$.
\end{enumerate}
}
\end{claim}

\textit{Proof:}
(1) and (2) hold since each element of $M$
occurs exactly once in each row and exactly once in each column of $M$ and (3) follows from Lemma \ref{Lemma 2.3}. This completes the proof of Claim \ref{Claim 6.2}.

Let $D=\{n+2, n+3,...,n+\Delta(G_{1})+3\}$ be a set of $\Delta(G_1)+2$ colors.
Since $G_1$ satisfies Conjecture \ref{Conjecture 1.1}, there exists a proper total coloring $g_2:V(G_1)\cup E(G_1)\rightarrow D$ of $G_1$.
By Vizing's theorem, there exists a proper edge coloring
$g_3:E(G_2)\to D$ of $G_2$, since
$\chi'(G_2)\leq\Delta(G_2)+1<\Delta(G_1)+2=|D|$.
We define a total coloring
$g:V(H_1)\cup E(H_1)\rightarrow C\cup D$ of $H_1$ by
\[
g(x)=
\begin{cases}
g_1(x), & \text{if } x\in V(G_2)\cup E(B(H_1)),\\
g_2(x), & \text{if } x\in V(G_1)\cup E(G_1),\\
g_3(x), & \text{if } x\in E(G_2).

\end{cases}
\]

Now, we color the elements of $H_{2}$. Define $g'_1$ using the elements of $M'$ as follows: 
\[
g_1'(x)=
\begin{cases}
m_{i+1,j}, & x=v'_i u'_j, 1\leq i\leq m, 1\leq j\leq n\\[1mm]
m_{m+2,j}, & x=u'_j, 1\leq j\leq n.
\end{cases}
\]

Consider the complete bipartite graph $B(H_2)$ with bipartitions $V(G'_1)$ and $V(G'_2)$, which is a subgraph of $H_2$.
Since $G'_1$ satisfies Conjecture \ref{Conjecture 1.1}, let $g'_2$ be the proper total coloring of $G'_{1}$ with $\Delta(G_1)+2$ colors in $D$. Let $g_3':E(G'_2)\rightarrow D$ be the proper edge coloring of $G'_2$ such that the edge coloring of $G'_2$ is exactly like the edge coloring of $G_2$. 
Analogous to $g$, we define a total coloring
$g':V(H_2)\cup E(H_2)\rightarrow C\cup D$ of $H_2$ by
\[
g'(x)=
\begin{cases}
g'_1(x), & \text{if } x\in V(G'_2)\cup E(B(H_2)),\\
g'_2(x), & \text{if } x\in V(G'_1)\cup E(G'_1),\\
g'_3(x), & \text{if } x\in E(G'_2).
\end{cases}
\]

\begin{claim}\label{Claim 6.3}
{\em For each $1\leq i\leq n$, the set $X_i=D\setminus
\big(C_{H_1}(u_i)\cup C_{H_2}(u'_i)\big)$ is non-empty.
}
\end{claim}

\textit{Proof:}
Since the edge coloring of $G_2$ and $G'_2$ is identical, we have
$D\cap C_{H_1}(u_i)
=D\cap C_{H_2}(u'_i)
=D_{G_2}(u_i)$.
By De Morgan's law,
$
X_i
=D\setminus\big(C_{H_1}(u_i)\cup C_{H_2}(u'_i)\big)
=(D\setminus C_{H_1}(u_i)) \cap (D\setminus C_{H_2}(u'_i))
=D\setminus D_{G_2}(u_i).
$
Since
$|D|=\Delta(G_1)+2>\Delta(G_2)
\geq |D_{G_2}(u_i)|$,
we obtain $X_i\neq\emptyset$. This completes the proof of Claim \ref{Claim 6.3}.

For every $1\leq i\leq n$, choose $x_i\in X_i$ and color $u_iu'_i$ with $x_i$. This is possible by Claim \ref{Claim 6.3}.
Define a total coloring $h:V(G)\cup E(G)\rightarrow C\cup D$ of $G$ by
\[h(x)=
\begin{cases}
g(x), & \text{if } x \text{ is an element of } H_1,\\[1ex]
g'(x), & \text{if } x \text{ is an element of } H_2,\\[1ex]
x_i, & \text{if } x \in \{u_iu_i' : 1 \leq i \leq n\}.
\end{cases}
\]

It is clear that $h$ is a proper total coloring of $G$ and $|C\cup D|=\Delta(G_1)+2+n+1= \bigl(\Delta(G_1)+n\bigr)+3$.

\begin{claim}\label{Claim 6.4}
{\em $C_{B(H_1)}(u_j)\neq C_{B(H_2)}(u_j')$ for each $1\leq j\leq n$.}
\end{claim}

\textit{Proof:}
The definitions of $g_1$ and $g_1'$, and Lemma \ref{Lemma 2.3} ensure that if $B(H_i)$ is the bipartite induced subgraph of $H_i$ $(i=1,2)$, then $C_{B(H_1)}(u_j)=\{m_{1,j},...,m_{m,j},m_{m+1,j}\}\neq \{m_{2,j},...,m_{m+2,j}\}= C_{B(H_2)}(u_j')$.

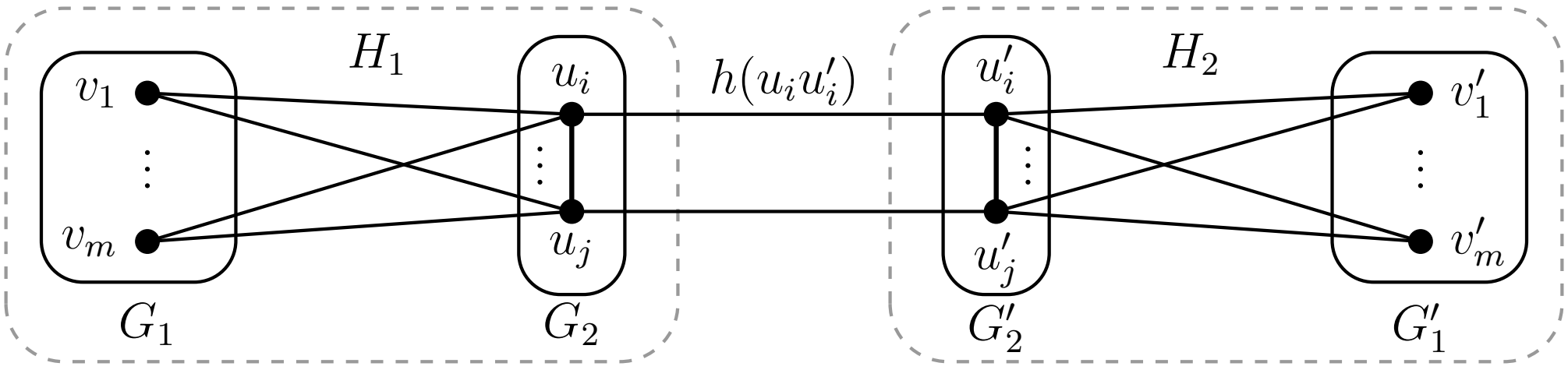
\begin{figure}[ht]
    \centering
    \begin{tikzpicture}[scale=1.5]

        \draw[thick, dashed, gray!80, rounded corners=14pt]
            (-4.4,-1.1) rectangle (-0.6,0.9);

        \draw[thick, dashed, gray!80, rounded corners=14pt]
            (0.6,-1.1) rectangle (4.4,0.9);

        \draw[thick, rounded corners=10pt]
            (-4.2,-0.65) rectangle (-3.1,0.65);
        \node[below=1pt] at (-3.6,-0.65) {$G_1$};

        \node[below=2pt] at (-2.3,0.9) {$H_1$};

        \draw[thick, rounded corners=10pt]
            (-1.5,-0.72) rectangle (-0.9,0.74);
        \node[below=1pt] at (-1.2,-0.65) {$G_2$};

        \draw[thick, rounded corners=10pt]
            (0.9,-0.72) rectangle (1.5,0.74);
        \node[below=1pt] at (1.2,-0.65) {$G_2'$};
        
        \node[below=2pt] at (2.3,0.9) {$H_2$};

        \draw[thick, rounded corners=10pt]
            (3.1,-0.65) rectangle (4.2,0.65);
        \node[below=1pt] at (3.6,-0.65) {$G_1'$};

        \fill (-3.6,0.42) circle (2pt) coordinate (U1);
        \fill (-3.6,-0.42) circle (2pt) coordinate (Um);
        \node[left=3pt] at (U1) {$v_1$};
        \node[left=3pt] at (Um) {$v_m$};
        \node at (-3.6,0.06) {$\vdots$};

        \fill (-1.2,0.3) circle (2pt) coordinate (V1);
        \fill (-1.2,-0.25) circle (2pt) coordinate (Vn);
        \node[above=1pt] at (V1) {$u_i$};
        \node[below=1pt] at (Vn) {$u_j$};
        \draw[very thick] (V1) -- (Vn);
        \node at (-1.38,0.08) {$\vdots$};

        \node[below=1pt] at (0,0.75) {$h(u_iu'_i)$};

        \fill (1.2,0.3) circle (2pt) coordinate (V1p);
        \fill (1.2,-0.25) circle (2pt) coordinate (Vnp);
        \node[above=1pt] at (V1p) {$u_i'$};
        \node[below=1pt] at (Vnp) {$u_j'$};
        \draw[very thick] (V1p) -- (Vnp);
        \node at (1.38,0.08) {$\vdots$};

        \fill (3.6,0.42) circle (2pt) coordinate (U1p);
        \fill (3.6,-0.42) circle (2pt) coordinate (Ump);
        \node[right=3pt] at (U1p) {$v_1'$};
        \node[right=3pt] at (Ump) {$v_m'$};
        \node at (3.6,0.06) {$\vdots$};

        \draw[thick] (U1) -- (V1);
        \draw[thick] (U1) -- (Vn);
        \draw[thick] (Um) -- (V1);
        \draw[thick] (Um) -- (Vn);

        \draw[thick] (V1) -- (V1p);
        \draw[thick] (Vn) -- (Vnp);

        \draw[thick] (V1p) -- (U1p);
        \draw[thick] (V1p) -- (Ump);
        \draw[thick] (Vnp) -- (U1p);
        \draw[thick] (Vnp) -- (Ump);

    \end{tikzpicture}
    \caption{Scenario of Case (i) where $u_i$ and $u_j$ are adjacent}
    \label{Figure 6}
\end{figure}

\begin{claim}\label{Claim 6.5}
{\em The coloring $h$ is an AVD-total coloring of $G$.}
\end{claim}

\textit{Proof:}
Pick any edge $uv\in E(G)$.

\textbf{Case (i):} Assume $u=u_i, v=u_j$ and $uv\in E(G_2)$ (see Fig. \ref{Figure 6}).
Then, \[C_{G}(u_i) = \{h(u_i u_i')\} \cup  D_{G_2}(u_i)\cup C_{B(H_1)}(u_i).\]

Since $C_{B(H_1)}(u_i)$ and $C_{B(H_1)}(u_j)$
are two different columns of the submatrix $M'$, we have 
\[C_{B(H_1)}(u_i)\neq C_{B(H_1)}(u_j).\] Moreover, there exists $y\in C_{B(H_1)}(u_i)\backslash C_{B(H_1)}(u_j)$.
As $y\in C$, whereas all colors assigned to the edges of $G_2$
and the edges $\{u_iu_i' : 1 \leq i \leq n\}$ belong to $D$, we obtain
$y\in C_G(u_i)\setminus C_G(u_j)$.
Thus, $C_G(u_i)\neq C_G(u_j)$.
Similarly, if $u=u'_i$, $v=u'_j$, and $uv\in E(G'_2)$ then $C_{G}(u'_i)\neq C_{G}(u'_j)$.

\textbf{Case (ii):} 
Suppose $u=u_i$ and $v=v_j$ such that $uv\in E(B(H_1))$. 
Then $|C_G(u_i)\cap C|=m+1$ and
$|C_G(v_j)\cap C|=n$.
Since $n>m+1$, we obtain
$C_G(u_i)\neq C_G(v_j)$.
Similarly, if $u=u'_i$ and $v=v'_j$ such that $u'_iv'_j\in E(B(H_2))$, then $C_G(u'_i)\neq C_{G}(v'_j)$.  

\textbf{Case (iii):}
Let $u=v_i, v=v_j$ such that $v_iv_j\in E(G_1)$. 
Then for $x\in \{i,j\}$,
\begin{center}
    $C_G(v_x)=D_{B(H_1)}(v_x)\cup C_{G_1}(v_x)$,
\end{center}
where $D_{B(H_1)}(v_x)\subseteq C$ and $C_{G_1}(v_x)\subseteq D$. By Claim \ref{Claim 6.2}, $D_{B(H_1)}(v_i)\neq D_{B(H_1)}(v_j)$.
Since $C\cap D=\emptyset$, we have $C_G(v_i)\neq C_G(v_j)$.
Similarly, if $uv\in E(G_1')$ then $C_G(u)\neq C_G(v)$.

\textbf{Case (iv):}
Let $u=u_i$, $v=u_i'$ where $u_iu'_i\in E(G)$.
Then, the following holds:
\begin{enumerate}
    \item $C_{B(H_1)}(u_i) \neq C_{B(H_2)} (u'_i)$ by Claim \ref{Claim 6.4},
    
    \item $C_G(u_i)=C_{B(H_1)}(u_i)\cup \{h(u_i u_i')\} \cup D_{G_2}(u_i)$,
    
    \item $C_G(u'_i)=C_{B(H_2)}(u'_i)\cup \{h(u_i u_i')\} \cup D_{G'_2}(u'_i)$,
    
    \item $C_{B(H_1)}(u_i), C_{B(H_2)}(u'_i)\subseteq C$,

    \item $D_{G_2}(u_i)=D_{G'_2}(u'_i)$.
\end{enumerate}

Consequently, $C_G(u_i) \neq C_G(u_i')$. 
This concludes the proof of Claim \ref{Claim 6.5}.
\end{proof}

The following result gives some applications of
Theorem \ref{Theorem 6.1}.

\begin{thm}\label{Theorem 6.6}
{\em Let $G_1$ be a graph of order $m\geq 2$ satisfying
Conjecture \ref{Conjecture 1.1}. Then:
\begin{enumerate}[$(i)$]
    \item if $\Delta(G_1)>2$ and $n>m+1$, then
    $G_1\blacktriangledown P_n$ and
    $G_1\blacktriangledown C_n$ satisfy Conjecture
    \ref{Conjecture 1.2};

    \item if $p,q\geq 2$, $p+q>m+1$, and
    $\Delta(G_1)>\max\{p,q\}$, then
    $G_1\blacktriangledown K_{p,q}$ satisfies Conjecture
    \ref{Conjecture 1.2}.
\end{enumerate}
}
\end{thm}
\section{Future Directions}
In Section 4, we investigated 
$\chi''_{a}(C_n\circ G)$ and $\chi''_{a}(G\circ C_n)$ for even integers $n\geq 3$ for certain classes of graphs $G$.
It would be interesting to determine the same for odd integers $n\geq 3$.
    

\end{document}